\documentclass[11pt, oneside]{amsart}
\usepackage[a4paper,margin=1in]{geometry}
\usepackage[T1]{fontenc}
\usepackage{amsfonts}
\usepackage{amssymb}
\usepackage{amsmath}
\usepackage{amsthm}
\usepackage{mathtools}
\usepackage{mathrsfs}
\usepackage{zref-clever}
\usepackage{hyperref}
\usepackage{stmaryrd}
\usepackage{tikz-cd}
\usepackage{enumitem}
\usepackage{multirow}
\usepackage{bbm}
\usepackage{comment}
\usepackage{float}
\usepackage{url}
\usepackage[en-GB]{datetime2}
\DTMlangsetup[en-GB]{ord=omit}
\allowdisplaybreaks

\zcsetup{cap,nameinlink=false}

\AddToHook{env/lemma/begin}{%
	\zcsetup{countertype={theorem=lemma}}}
\AddToHook{env/proposition/begin}{%
	\zcsetup{countertype={theorem=proposition}}}
\AddToHook{env/corollary/begin}{%
	\zcsetup{countertype={theorem=corollary}}}
\AddToHook{env/conjecture/begin}{%
	\zcsetup{countertype={theorem=conjecture}}}
\AddToHook{env/remark/begin}{%
	\zcsetup{countertype={theorem=remark}}}
\AddToHook{env/example/begin}{%
	\zcsetup{countertype={theorem=example}}}

\zcRefTypeSetup{question}{
	Name-sg = Question ,
	name-sg = question ,
	Name-pl = Questions ,
	name-pl = questions ,
}

\zcRefTypeSetup{conjecture}{
	Name-sg = Conjecture ,
	name-sg = conjecture ,
	Name-pl = Conjectures ,
	name-pl = conjectures ,
}

\zcRefTypeSetup{remark}{
	Name-sg = Remark ,
	name-sg = remark ,
	Name-pl = Remarks ,
	name-pl = remarks ,
}

\zcRefTypeSetup{example}{
	Name-sg = Example ,
	name-sg = example ,
	Name-pl = Examples ,
	name-pl = examples ,
}

\newtheorem{theorem}{Theorem}[section]
\newtheorem{lemma}[theorem]{Lemma}
\newtheorem{proposition}[theorem]{Proposition}
\newtheorem{corollary}[theorem]{Corollary}

\theoremstyle{definition}

\theoremstyle{remark}
\newtheorem{remark}[theorem]{Remark}

\def\MR#1{}
\newcommand\m[1]{\begin{pmatrix}#1\end{pmatrix}}
\newcommand\bm[1]{\begin{bmatrix}#1\end{bmatrix}}
\newcommand\sm[1]{\begin{psmallmatrix}#1\end{psmallmatrix}}

\newcommand\cl[1]{\mathcal{#1}}
\newcommand\fr[1]{\mathfrak{#1}}
\newcommand\ov[1]{\overline{#1}}
\newcommand\wt[1]{\widetilde{#1}}
\newcommand\wh[1]{\widehat{#1}}

\newcommand{\Q}{\mathbb{Q}}
\newcommand{\Z}{\mathbb{Z}}
\newcommand{\R}{\mathbb{R}}
\newcommand{\C}{\mathbb{C}}
\newcommand{\A}{\mathbb{A}}

\newcommand{\eps}{\varepsilon}

\def\thin{{\hspace{1pt}}}

\newcommand{\N}{\mathrm{N}}

\newcommand{\GL}{\mathrm{GL}}

\newcommand{\SL}{\mathrm{SL}}

\newcommand{\tr}{\mathrm{tr}}

\newcommand{\Ker}{\mathrm{Ker}}

\newcommand{\Ind}{\mathrm{Ind}}

\newcommand{\lcm}{\mathrm{lcm}}

\newcommand{\Span}{\mathrm{Span}}

\newcommand{\dif}{\mathrm{d}}
\renewcommand{\Re}{\operatorname{Re}}

\newcommand{\SG}{\mathrm{S}\Gamma}

\title{A converse theorem for $\GL(2)$ with unramified twists}
\author{Shenghao Li}
\address{University of Maryland, College Park, MD 20742, USA}
\email{shenghao@umd.edu}
\author{Pengcheng Zhang}
\address{Institut des Hautes \'Etudes Scientifiques, CNRS, Laboratoire Alexander Grothendieck, 35 route de Chartres, Bures-sur-Yvette 91440, France}
\email{pzhang@ihes.fr}
\date{\today}

\begin{document}

\begin{abstract}
    We prove a converse theorem for $\GL(2)$ assuming only unramified twists over a number field that is not $\Q$ or imaginary quadratic. This substantially generalizes previously known results over the relevant fields in that the hypotheses on ramified twists are removed completely. The proof builds on ideas from the works of Cogdell--Piatetski-Shapiro, Booker--Krishnamurthy, and the second author.
\end{abstract}

\maketitle

\setcounter{tocdepth}{1}
\tableofcontents

\section{Introduction}

The study of converse theorems for automorphic forms, namely recovering automorphy from $L$-series, first began with the works of Hecke \cite{hecke} and Weil \cite{weil}. In the setting of $\GL(2)$, this was later generalized by Jacquet--Langlands \cite{JacquetLanglands1970} using the language of automorphic representations, and it was further extended by Booker--Krishnamurthy \cite{booker-krishnamurthy-2011,booker-krishnamurthy-2013}.

In most of these cases of converse theorems for $\GL(2)$, certain analytic properties were imposed on the $L$-functions twisted by ramified characters. In this paper, however, we prove a converse theorem for $\GL(2)$ assuming only unramified twists over a number field that is not $\Q$ or imaginary quadratic. That is, we manage to remove all the hypotheses on ramified twists when the base field is not $\Q$ or imaginary quadratic.

\begin{theorem}
\label{main-thm}
Let $F$ be a number field that is not $\Q$ or an imaginary quadratic field.  Let
\[
 \pi=\bigotimes_v{}'\pi_v 
\]
be an irreducible admissible representation of $\GL_2(\A_F)$ with automorphic central character $\omega_\pi$. Suppose that for every Hecke character $\chi:F^\times\backslash\A_F^\times\to\C^\times$ that is unramified at every finite place, the completed Rankin--Selberg product
\[
 \Lambda(s,\pi\times\chi)=\prod_v L(s,\pi_v\times\chi_v)
\]
converges absolutely in some right half plane, extends to an entire function of finite order, and satisfies
\[
 \Lambda(s,\pi\times\chi)
 =\eps(s,\pi\times\chi)\,
   \Lambda(1-s,\widetilde\pi\times\widetilde\chi),
\]
where $\eps(s,\pi\times\chi)=\prod_v\eps(s,\pi_v\times\chi_v)$ with each $\eps(s,\pi_v\times\chi_v)$ being the standard local $\eps$-factor.

Then there is a unique isobaric automorphic representation
\[
 \Pi=\bigotimes_v{}'\Pi_v
\]
of $\GL_2(\A_F)$ such that $\Pi_v\simeq\pi_v$ at every finite place $v$ where $\pi_v$ is unramified.
\end{theorem}

\begin{remark}
We make several remarks on the theorem.
\begin{enumerate}[label=(\arabic*)]
    \item In the setting of $\GL(n)$, converse theorems were notably investigated by Piatetski-Shapiro and Cogdell \cite{ps-converse,cogdell-ps-i,cogdell-ps-ii} (see also \cite{cogdell-2014}). Analogous results for $\GL(n)$ assuming twists by unramified representations of lower ranks were first established in \cite[Theorem~3]{cogdell-ps-i}, under the assumptions that $n\geq 3$ and the base field has class number $1$. Booker and Krishnamurthy \cite{booker-krishnamurthy-gln} later removed the class number $1$ condition. In this direction, \zcref{main-thm} is a natural extension of their results to $\GL(2)$ over the relevant number fields.
    \item \zcref{main-thm} should also be viewed as a natural generalization of \cite{zhang-hmf}, which proves a converse theorem for Hilbert modular forms assuming only unramified twists. 
    \item There have been partial results in the case when $F=\Q$, including \cite{conrey-farmer,conrey-farmer-david-odgers,conjexthecke, bedert-cooper-oliver-zhang,zhang2026-3236,booker-lee-zubrilina}.
\end{enumerate}
\end{remark}

We briefly discuss the proof strategy before ending the introduction. Following \cite{cogdell-ps-i,booker-krishnamurthy-gln}, we first construct and prove transformation properties of two Whittaker sums $U_\xi$ and $V_\xi$ and use them to define a family of functions $\Phi_{\xi_\infty,j}$. Then, following \cite{zhang-hmf}, we establish the classical automorphy of those functions $\Phi_{\xi_\infty,j}$ using the interplay of the Hecke and the Fricke actions, and assemble them to an adelic automorphic form $\Phi_{\xi_\infty}$. Finally, we show that $\Phi_{\xi_\infty}$ is in fact a Hecke eigenform and gives rise to the required isobaric representation.

\subsection*{Acknowledgements}

The authors would like to thank Andrew Booker for first pointing out that the method in \cite{zhang-hmf} may be generalized, as well as for useful correspondence and notes he provided us with. Part of the work was conducted during PZ's stay at Max Planck Institute for Mathematics. He therefore thanks Max Planck Institute for Mathematics for their hospitality and relevant support. PZ also acknowledges funding by the European Union (ERC, FourIntExP, 101078782).

\subsection*{Disclosure of AI use}

The main strategy of this paper was due to the authors while some of the details were filled in with the assistance of GPT. The paper itself was written solely by the authors, and the authors take full responsibility for the correctness of this paper.

\section{Preliminaries}

Let $F$ be a number field as before. Let $\A_F$ be the ring of adeles of $F$. Let $F_\infty=F\otimes_\Q\R$ and $\A_{F,f}$ be the ring of finite adeles of $F$. Let $\cl{O}_F$ be the ring of integers of $F$, $\wh{\cl{O}}_F$ be its profinite completion, and $\fr{d}$ be the different. Let $h$ be the class number of $F$. For a place $v$ of $F$, let $F_v$ be the completion of $F$ at $v$. For $v<\infty$, let $\cl{O}_{F,v}$ be the ring of integers of $F_v$, $\varpi_v$ be a uniformizer of $\cl{O}_{F,v}$, and $\fr{p}_v$ be the maximal ideal of $\cl{O}_{F,v}$. Throughout this paper, we may implicitly view $F$ inside $\A_F$, $F_\infty$, or $\A_{F,f}$ under the diagonal embedding and view $F_v$ inside $\A_F$, $F_\infty$ (if $v\mid\infty$), or $\A_{F,f}$ (if $v<\infty$) under the component embedding. 

We will typically focus on the group $\GL_2$. In this case, let
\[
    K_v:=\begin{cases}\GL_2(\cl{O}_{F,v}) &\text{ if }v<\infty, \\
    O_2(\R) &\text{ if }F_v=\R, \\
    U_2(\C) &\text{ if }F_v=\C.\end{cases}
\]
Let
\[
    \fr{g}_\infty=\mathrm{Lie}(\GL_2(F_\infty))_\C,\qquad K_\infty=\prod_{v\mid\infty} K_v.
\]
For a ring $R$, we write
\begin{align*}
    P_2(R)&:=\bigg\{\m{x&y\\0&1}\,\bigg|\,x\in R^\times,\,y\in R\bigg\}, \\
    Q_2(R)&:=\bigg\{\m{1&0\\y&x}\,\bigg|\,x\in R^\times,\,y\in R\bigg\}, \\
    Z(R)&:=\bigg\{\m{x&0\\0&x}\,\bigg|\,x\in R^\times\bigg\}.
\end{align*}

For a representation $\sigma=\bigotimes_v'\sigma_v$ of $\GL_2(\A_F)$, we let $V_{\sigma_v}$ denote the space of $\sigma_v$ if $v<\infty$, and let $V_{\sigma_v}$ denote the underlying $(\mathfrak{g}_{\infty},K_{\infty})$-module of $\sigma_v$ if $v\mid\infty$. We will also write $\sigma_\infty=\bigotimes_{v\mid\infty}\sigma_v$ and $\sigma_f=\bigotimes_{v<\infty}'\sigma_v$. At the archimedean places, we will consider induced representations and continuous Whittaker functionals in the smooth Casselman--Wallach category. We will pass to the underlying $(\mathfrak{g}_{\infty},K_{\infty})$-module when discussing $K_{\infty}$-finite vectors. Throughout this paper, we fix an additive character $\psi=\otimes_v\psi_v$ of $F\backslash\A_F$ with conductor $\fr{d}^{-1}$.

\subsection{The local factors}

We now briefly recall the definitions of $L(s,\pi_v\times\chi_v)$ and $\eps(s,\pi_v\times\chi_v)$ that appear in \zcref{main-thm} for the representation $\pi_v$ that is not necessarily generic.

We first recall that a representation of $\GL_n(F_v)$ is \emph{generic} if it admits a nonzero $\psi_v$-Whittaker functional, and \emph{of Whittaker type} if such functional is unique up to scalar. For any representation $\tau_v$ of Whittaker type, let $\cl{W}(\tau_v,\psi_v)$ denote its Whittaker model with respect to $\psi_v$.

Let $\pi=\bigotimes_v'\pi_v$ be an irreducible admissible representation of $\GL_2(\A_F)$ with automorphic central character $\omega_\pi$. For a place $v$, we say that a representation of $\GL_n(F_v)$ is an \emph{induced representation of Langlands type} if it is of the form
\[
    \Ind_{P(F_v)}^{\GL_n(F_v)}\bigl(\delta_1|\det|_v^{e_1}\boxtimes\cdots\boxtimes\delta_r|\det|_v^{e_r}\bigr),
\]
where the induction is the normalized parabolic induction, each $\delta_i$ is an irreducible tempered representation of $\GL_{n_i}(F_v)$ with $n=n_1+\cdots+n_r$, $P$ is a parabolic subgroup corresponding to the partition $n=n_1+\cdots+n_r$, and each $e_i\in\R$ with $e_1>\cdots>e_r$. 

\begin{proposition}
\zlabel{rep-xiv-prop}
    For each place $v$, there exists a standard module $\Xi_v$ of $\GL_2(F_v)$ that is an induced representation of Langlands type satisfying that
    \begin{enumerate}[label=\rm{(\arabic*)}]
        \item $\pi_v$ is the unique irreducible quotient of $\Xi_v$ if $v<\infty$, and $\pi_v$ is the underlying Harish-Chandra module of the unique irreducible quotient of $\Xi_v$ if $v\mid\infty$;
        \item $\Xi_v$ is of Whittaker type;
        \item the standard map $V_{\Xi_v}\rightarrow\cl{W}(\Xi_v,\psi_v)$ given by $f\mapsto W_f$ is bijective;
        \item any irreducible constituent of $\Xi_v$ has the same central character $\omega_{\pi_v}$ as $\pi_v$. 
    \end{enumerate}
\end{proposition}
\begin{proof}
    The existence of $\Xi_v$ having $\pi_v$ as its unique irreducible quotient follows from the Langlands quotient theorem. Assertions (2) and (3) follow from \cite[\S 1.1, Proposition 3.2]{jacquet1983whittaker} at non-archimedean places, and the proof of \cite[Lemma 2.5]{jacquet} at archimedean places. The last statement follows directly from the definition.
\end{proof}

Fix a place $v$ and let $\Xi_v$ be given by \zcref{rep-xiv-prop}. Define $\Xi_f:=\otimes'_{v<\infty}\Xi_v$. For every character $\chi_v:F_v^\times\rightarrow\C^\times$, we adopt the definitions
\begin{align*}
    L(s,\pi_v\times\chi_v)&:=L(s,\Xi_v\times\chi_v) \\
    \eps(s,\pi_v\times\chi_v)&:=\eps(s,\Xi_v\times\chi_v)   
\end{align*}
following \cite[p.~458]{jacquet-ps-shalika} and \cite[\S~3.1]{booker-krishnamurthy-gln}. Here the definitions of the right hand sides are given by \cite[Theorem~2.7]{jacquet-ps-shalika} and \cite{jacquet-shalika} (see also \cite{jacquet}).

\subsection{The representations at archimedean places}
\zlabel{archimedean-rep}

Let $\pi=\bigotimes'_v\pi_v$ as before. For each $v\mid\infty$, we will replace $\pi_v$ by a suitable irreducible generic representation $\pi'_v$. Then, we will show that it suffices to consider $\pi'=\bigotimes_{v\mid\infty}\pi_v'\otimes\bigotimes_{v<\infty}\pi_v$ in \zcref{main-thm}.

Fix a place $v\mid\infty$ and let $\Xi_v$ be the representation given by \zcref{rep-xiv-prop}. Let $V_{\Xi_v}$ be the representation space of $\Xi_v$. By \cite[p.~65]{jacquet}, there exists a unique nonzero minimal invariant subspace $V_0\subseteq V_{\Xi_v}$ which is generic. By \cite[Lemma~2.4]{jacquet}, any nonzero $\psi_v$-Whittaker functional on $V_{\Xi_v}$ will restrict to a nonzero one on $V_0$.

Now, let $\pi_v'$ be the underlying Harish-Chandra module corresponding to $V_0$. Fix a character $\chi_v:F_v^\times\rightarrow\C^\times$. Recall that the $\gamma$-factor for $(\pi_v,\chi_v)$ (and similarly for $(\pi'_v,\chi_v)$) is defined by
\[
    \gamma(s,\pi_v\times\chi_v):=\frac{\eps(s,\pi_v\times\chi_v)L(1-s,\wt{\pi}_v\times\wt{\chi}_v)}{L(s,\pi_v\times\chi_v)}.
\]
Then, we have the following two results.

\begin{proposition}
\zlabel{archimedean-l-factor}
    We have
    \[
        L(s,\pi'_v\times\chi_v)=f(s)L(s,\pi_v\times\chi_v)
    \]
    for some nonzero polynomial $f(s)$, and
    \[
        \gamma(s,\pi'_v\times\chi_v)=\gamma(s,\pi_v\times\chi_v).
    \]
\end{proposition}
\begin{proof}
    See \cite[\S 3.1]{booker-krishnamurthy-gln}.
\end{proof}

\begin{proposition}
\zlabel{change-of-rep}
    Let $\pi=\bigotimes'_v\pi_v$ be an irreducible admissible representation of $\GL_2(\A_F)$ satisfying all the assumptions in \zcref{main-thm}. Let $\pi'=\bigotimes_{v\mid\infty}\pi_v'\otimes\bigotimes'_{v<\infty}\pi_v$. Then, $\pi'$ also satisfies all the assumptions in \zcref{main-thm}.
\end{proposition}
\begin{proof}
    Fix a Hecke character $\chi:F^\times\backslash\A_F^\times\rightarrow\C^\times$. Write
    \[
        \Lambda(s,\pi'\times\chi):=\prod_v L(s,\pi'_v\times\chi_v).
    \]
    By \zcref{archimedean-l-factor}, there exists a polynomial $P(s)$ such that
    \[
        \Lambda(s,\pi'\times\chi)=P(s)\Lambda(s,\pi\times\chi).
    \]
    In particular, this implies that $\Lambda(s,\pi'\times\chi)$ converges absolutely in some right half plane and extends to an entire function of finite order.
    
    For the functional equations, we first recall the $\gamma$-factor for $(\pi',\chi)$
    \[
        \gamma(s,\pi'\times\chi):=\frac{\eps(s,\pi'\times\chi)\Lambda(1-s,\wt{\pi}'\times\wt{\chi})}{\Lambda(s,\pi'\times\chi)}
    \]
    and similarly for $(\pi,\chi)$. Then, it is easy to check using \zcref{archimedean-l-factor} that we have
    \[
        \gamma(s,\pi'\times\chi)=\gamma(s,\pi\times\chi).
    \]
    The functional equations for $(\pi',\chi)$ then follow from those for $(\pi,\chi)$.
\end{proof}

An immediate corollary of \zcref{change-of-rep} is that by replacing $\pi$ with $\pi'$, it suffices to prove \zcref{main-thm} assuming that $\pi_v$ is generic for all $v\mid\infty$, which we will do from now on. Since $\pi_v$ is now assumed to be generic, we may reconsider the standard module $\Xi_v$ associated to $\pi_v$ and deduce that $\Xi_v$ is irreducible by \cite[Lemma~2.5]{jacquet}. Thus, we may identify $V_{\Xi_v}$ as the Casselman--Wallach globalization of $V_{\pi_v}$, and in particular,
\[
    (V_{\Xi_v})_{K_v\text{-fin}}\cong V_{\pi_v}.
\]

\subsection{Isobaric representations}

We now recall the definition of an isobaric representation. We will also show that it suffices to prove the existence of an irreducible automorphic representation satisfying the properties in \zcref{main-thm}.

Let $n=n_1+\cdots+n_r$ be a partition of $n$, let $\sigma_i$ be an irreducible cuspidal automorphic representation of $\GL_{n_i}(\A_F)$, and let $P$ be a parabolic subgroup corresponding to the partition $n=n_1+\cdots+n_r$. For each place $v$, let $J_v$ be the Langlands subquotient of 
\[
    I_v=\Ind_{P(F_v)}^{\GL_n(F_v)}
(\sigma_{1,v}\otimes\cdots\otimes\sigma_{r,v}).
\]
Then,
\[
    \sigma_1\boxplus\cdots\boxplus\sigma_r:=\bigotimes_v{}'J_v
\]
is called the \emph{isobaric sum} of $\sigma_1,\ldots,\sigma_r$. It is irreducible and automorphic by \cite{langlands-notion} (see also \cite[Theorem~10.7.5]{getz-hahn}). We say that an automorphic representation $\Pi$ of $\GL_n(\A_F)$ is \emph{isobaric} if $\Pi=\sigma_1\boxplus\cdots\boxplus\sigma_r$ for some irreducible cuspidal automorphic representations $\sigma_i$.

\begin{proposition}
\zlabel{autom-isobaric}
    Let
    \[
        \Sigma=\bigotimes_v{}'\Sigma_v
    \]
    be an irreducible automorphic representation of $\GL_n(\A_F)$. Then, there exists an isobaric representation $\Pi$ of $\GL_n(\A_F)$ such that $\Pi_v\cong\Sigma_v$ at every finite place $v$ where $\Sigma_v$ is unramified.
\end{proposition}
\begin{proof}
    By \cite[Proposition~2]{langlands-notion}, there exist a partition $n=n_1+\cdots+n_r$ and irreducible cuspidal automorphic representations $\sigma_i$ of $\GL_{n_i}(\A_F)$ such that $\Sigma$ is an irreducible subquotient of
    \[
        I=\Ind_{P(\A_F)}^{\GL_n(\A_F)}
        (\sigma_1\otimes\cdots\otimes\sigma_r),
    \]
    where $P$ is a parabolic subgroup corresponding to the partition $n=n_1+\cdots+n_r$.
    
    Now, let
    \[
        \Pi:=\sigma_1\boxplus\cdots\boxplus\sigma_r
    \]
    be an isobaric representation. Fix a place $v$ where $\Sigma_v$ is unramified. Since $\Sigma_v$ is a subquotient of $I_v$, this implies that $I_v$ is unramified, and hence its Langlands subquotient $\Pi_v$ is unramified. As $I_v$ has a unique spherical constituent, it follows that $\Sigma_v\cong\Pi_v$.
\end{proof}

An immediate corollary of \zcref{autom-isobaric} is that in \zcref{main-thm}, it suffices to first prove the existence of an irreducible automorphic representation $\Pi$ satisfying that $\Pi_v\cong\pi_v$ at every finite place $v$ where $\pi_v$ is unramified.

\subsection{Congruence subgroups}

We now recall the definitions of certain congruence subgroups. Assuming that $F$ is not $\Q$ or imaginary quadratic, we will also prove a group generation result that is crucial for establishing the automorphy in \zcref{establish-automorphy}.

For $v<\infty$ and any integer $m\geq0$, define
\begin{align*}
    K_{0,v}(\fr{p}_v^m)&:=\bigg\{\m{a&b\\c&d}\in\GL_2(\cl{O}_{F,v})\,\bigg|\,c\in\fr{p}_v^m\bigg\}, \\
    K_{1,v}(\fr{p}_v^m)&:=\bigg\{\m{a&b\\c&d}\in\GL_2(\cl{O}_{F,v})\,\bigg|\,c\in\fr{p}_v^m,\,d-1\in\fr{p}_v^m\bigg\}.
\end{align*}
Now, for a nonzero integral ideal $\fr{m}$ of $\cl{O}_F$, define
\[
    K_i(\fr{m}):=\prod_{v<\infty}K_{i,v}(\fr{p}_v^{m_v})
\]
for $i=0,1$, where $m_v$ is the unique nonnegative integer satisfying that $\fr{m}=\prod_v(\fr{p}_v\cap\cl{O}_F)^{m_v}$.

By strong approximation for $\SL_2$, it is known that $\GL_2(F)\backslash\GL_2(\A_F)/\GL_2(F_\infty)K_1(\fr{m})$ is finite with cardinality equal to the class number $h$ of $F$. Let $\{t_1,\ldots,t_h\}\subseteq\wh{\cl{O}}_F$ be a set of representatives for the ideal class group of $F$ and let $\fr{t}_j$ denote the integral ideal generated by $t_j$. In particular, it is possible to choose
\[
    g_j:=\m{t_j^{-1}&0\\0&1}\in\GL_2(\A_{F,f})
\]
so that
\begin{align}
\label{adelic-decompose}
    \GL_2(\A_F)=\bigsqcup_{j=1}^h \GL_2(F)g_j\GL_2(F_\infty)K_1(\fr{m}).
\end{align}
From this, it follows that
\[
    \GL_2(F)\backslash\GL_2(\A_F)/K_1(\fr{m})=\bigsqcup_{j=1}^h\Gamma_{1,j}(\fr{m})\backslash\GL_2(F_\infty),
\]
where
\[
    \Gamma_{1,j}(\fr{m})=\{\gamma\in\GL_2(F)\mid \gamma\in g_jK_1(\fr{m})g_j^{-1}\},
\]
viewed as a subgroup of $\GL_2(F_\infty)$ via the diagonal embedding. Explicitly, we have
\[
    \Gamma_{1,j}(\fr{m}):=\bigg\{\m{a&b\\c&d}\in\GL_2(F)\,\bigg|\, a\in\cl{O}_F,\,b\in\fr{t}_j^{-1},\,c\in\fr{t}_j\fr{m},\,d-1\in\fr{m},\,ad-bc\in\cl{O}_F^\times\bigg\}.
\]
We will now discuss the generators of $\Gamma_{1,j}(\fr{m})$.

We first recall a special case of a generating result given by \cite{vaserstein} (see also \cite{liehl}). For two nonzero ideals $I_1$ and $I_2$ of $\cl{O}_F$, define
\[
    G(I_1,I_2):=\bigg\{\m{a&b\\c&d}\in\SL_2(\cl{O}_F)\;\bigg|\; a-1,d-1\in I_1I_2,\;b\in I_1,\;c\in I_2\bigg\}
\]
and define $E(I_1,I_2)$ to be the subgroup of $\SL_2(\cl{O}_F)$ generated by matrices of the form $\sm{1&b\\0&1}$ and $\sm{1&0\\c&1}$ for $b\in I_1$ and $c\in I_2$.

\begin{theorem}
\zlabel{vaserstein}
    Suppose that $\cl{O}_F$ has infinitely many units. Then, for any nonzero ideals $I_1,I_2$ of $\cl{O}_F$, $E(I_1,I_2)$ is a finite index subgroup of $G(I_1,I_2)$.
\end{theorem}
\begin{proof}
    See \cite{vaserstein,liehl}.
\end{proof}

Now, for two nonzero ideals $\fr{t}$ and $\fr{m}$ of $\cl{O}_F$, define
\begin{align*}
    \Gamma_1(\fr{t},\fr{m})&:=\bigg\{\m{a&b\\c&d}\in\GL_2(F)\,\bigg|\, a\in\cl{O}_F,\,b\in\fr{t}^{-1},\,c\in\fr{t}\fr{m},\,d-1\in\fr{m},\,ad-bc\in\cl{O}_F^\times\bigg\}, \\
    \SG_1(\fr{t},\fr{m})&:=\Gamma_1(\fr{t},\fr{m})\cap\SL_2(\cl{O}_F)=\bigg\{\m{a&b\\c&d}\in\SL_2(\cl{O}_F)\,\bigg|\, a-1,d-1\in\fr{m},\,c\in\fr{t}\fr{m}\bigg\}.
\end{align*}
Following the strategies in \cite[\S~4]{zhang-hmf}, we have the following results.

\begin{proposition}
\zlabel{sgamma1-finite-index}
    Let $F$ be a number field that is not $\Q$ or an imaginary quadratic field. Let $\fr{t}$ and $\fr{m}$ be nonzero ideals of $\cl{O}_F$. Then, the matrices $\sm{1&b\\0&1}$ and $\sm{1&0\\c&1}$ for $b\in\cl{O}_F$ and $c\in\fr{tm}$ generate a finite index subgroup of $\SG_1(\fr{t},\fr{m})$.
\end{proposition}
\begin{proof}
    Since $F$ is not $\Q$ or an imaginary quadratic field, $\cl{O}_F$ has infinitely many units, so \zcref{vaserstein} applies. In particular, the matrices $\sm{1&b\\0&1}$ and $\sm{1&0\\c&1}$ for $b\in\cl{O}_F$ and $c\in\fr{tm}$ generate a finite index subgroup of $G(\cl{O}_F,\fr{tm})=\big\{\sm{a&b\\c&d}\in\SL_2(\cl{O}_F)\mid\sm{a&b\\c&d}\equiv\sm{1&*\\0&1}\pmod{\fr{tm}}\big\}$, which is then a finite index subgroup of $\SG_1(\fr{t},\fr{m})$. The result then follows.
\end{proof}

\begin{proposition}
\zlabel{gamma1-generator}
    Let $F$ be a number field. Let $\fr{t}$ and $\fr{m}$ be nonzero ideals of $\cl{O}_F$. Then, $\Gamma_1(\fr{t},\fr{m})$ is generated by $\SG_1(\fr{t},\fr{m})$ and matrices of the form $\sm{1&b\\0&1}$ and $\sm{\eps&0\\0&1}$ for $b\in\fr{t}^{-1}$ and $\eps\in\cl{O}_F^\times$.
\end{proposition}
\begin{proof}
    Let $\gamma\in\Gamma_1(\fr{t},\fr{m})$ with $\eps=\det\gamma\in\cl{O}_F^\times$. By replacing $\gamma$ with $\sm{\eps^{-1}&0\\0&1}\gamma$, we may assume that $\det\gamma=1$ and we will then show that $\gamma$ is generated by $\SG_1(\fr{t},\fr{m})$ and matrices of the form $\sm{1&\alpha\\0&1}$ for $\alpha\in\fr{t}^{-1}$.

    Write $\gamma=\sm{a&b\\c&d}$. We first show that by replacing $\gamma$ with $\sm{1&l\\0&1}\gamma$ for some suitable $l\in\fr{t}^{-1}$, we may assume that $(a)$ and $\fr{t}$ are coprime. By the Chinese remainder theorem, we may choose $r\in\cl{O}_F$ such that
    \[
        r\equiv\begin{cases}1\pmod{\fr{p}} &\text{ if }\fr{p}\mid(a), \\
        0\pmod{\fr{p}} &\text{ if }\fr{p}\nmid(a),\end{cases}
    \]
    for every prime $\fr{p}\mid\fr{t}$. Since $b\in\fr{t}^{-1}$, we have $rb\in\fr{t}^{-1}$. Now, consider $\sm{1&rb\\0&1}\gamma=\sm{a+rbc&b+rbd\\c&d}$. As $bc=ad-1$, we have
    \[
        a+rbc\equiv\begin{cases}-1\pmod{\fr{p}} &\text{ if }\fr{p}\mid(a), \\
        a\pmod{\fr{p}} &\text{ if }\fr{p}\nmid(a),\end{cases}
    \]
    for every prime $\fr{p}\mid\fr{t}$. In particular, $a+rbc\notin\fr{p}$ for every prime $\fr{p}\mid\fr{t}$, so $(a+rbc)$ is coprime to~$\fr{t}$. Hence, we may replace $\gamma$ by $\sm{1&rb\\0&1}\gamma$ to assume that $(a)$ and $\fr{t}$ are coprime.

    As $(a)$ and $\fr{t}$ are coprime, there exists $n\in\cl{O}_F$ such that $an+1\in\fr{t}$. Now,
    \[
        \gamma\m{1&bn\\0&1}=\m{a&b(an+1)\\c&bcn+d}.
    \]
    Here $b(an+1)\in\cl{O}_F$ since $b\in\fr{t}^{-1}$ and $an+1\in\fr{t}$, and $bcn+d-1\in\fr{m}$ since $b\in\fr{t}^{-1}$, $c\in\fr{tm}$, and $d-1\in\fr{m}$. Hence, $\gamma\sm{1&bn\\0&1}\in\SG_1(\fr{t},\fr{m})$.
\end{proof}

\subsection{The spherical Hecke algebra}

Fix a finite place $v$ of $F$ where $\pi_v$ is unramified. Let $\cl{H}(\GL_2(F_v),K_v)$ be the \emph{spherical Hecke algebra}, which consists of compactly supported, complex-valued, and bi-$K_v$-invariant functions on $\GL_2(F_v)$. We define an action of $\cl{H}(\GL_2(F_v),K_v)$ on $V_{\pi_v}$ by
\[
    \pi_v(H)\xi_v:=\int_{\GL_2(F_v)}H(h)\pi_v(h)\xi_v\dif h
\]
for $\xi_v\in V_{\pi_v}$ and $H\in \cl{H}(\GL_2(F_v),K_v)$. We also define $\Xi_v(H)\xi_v$ similarly for $\xi_v\in V_{\Xi_v}$. 

Now, $V_{\pi_v}^{K_v}$ is one-dimensional since $\pi_v$ is unramified. Hence, for any nonzero vector $\xi_v\in V_{\pi_v}^{K_v}$ and $H\in\cl{H}(\GL_2(F_v),K_v)$, we have
\[
    \pi_v(H)\xi_v=\lambda_{\pi_v}(H)\xi_v
\]
for some $\lambda_{\pi_v}(H)\in\C$. It is easy to check that $\lambda_{\pi_v}(H)$ is independent of the choice of $\xi_v$. Therefore, we obtain a homomorphism $\lambda_{\pi_v}:\cl{H}(\GL_2(F_v),K_v)\rightarrow\C$. We may repeat the same process for $\Xi_v$ to obtain another map $\lambda_{\Xi_v}$. Since the projection $V_{\Xi_v}\twoheadrightarrow V_{\pi_v}$ induces an isomorphism $V_{\Xi_v}^{K_v}\rightarrow V_{\pi_v}^{K_v}$, this implies that $\lambda_{\pi_v}=\lambda_{\Xi_v}$.

\begin{lemma}
\zlabel{hecke-action-on-xiv}
    Let $\xi_v\in V_{\Xi_v}^{K_v}$. Let $\gamma,\gamma_1,\ldots,\gamma_l\in\GL_2(F_v)$ be such that $K_v\gamma K_v=\bigsqcup_{i=1}^l\gamma_iK_v$. Then,
    \[
        \sum_{i=1}^l \Xi_v(\gamma_i)\xi_v=\lambda_{\Xi_v}(\mathbf{1}_{K_v\gamma K_v})\xi_v.
    \]
    Moreover, for all $P\in K_v$,
    \[
        \sum_{i=1}^l \Xi_v(P^{-1}\gamma_iP)\xi_v=\lambda_{\Xi_v}(\mathbf{1}_{K_v\gamma K_v})\xi_v.
    \]
\end{lemma}
\begin{proof}
    The first part just follows from direct computations. For the second part, we have
    \[
        \sum_{i=1}^l \Xi_v(P^{-1}\gamma_iP)\xi_v=\Xi_v(P^{-1})\bigg(\sum_{i=1}^l \Xi_v(\gamma_i)\xi_v\bigg)=\Xi_v(P^{-1})\big(\lambda_{\Xi_v}(\mathbf{1}_{K_v\gamma K_v})\xi_v\big)=\lambda_{\Xi_v}(\mathbf{1}_{K_v\gamma K_v})\xi_v.
    \]
\end{proof}

\section{The Whittaker sums}

In this section, we construct two Whittaker sums $U_{\xi}$ and $V_{\xi}$ depending on a chosen vector $\xi$ in the space of $\bigotimes_{v\mid \infty}\pi_v\otimes \bigotimes'_{v<\infty}\Xi_v$, and prove some transformation properties of them. We mainly follow the methods in \cite{cogdell-ps-i,booker-krishnamurthy-gln}.

\subsection{The vectors at finite places}
\zlabel{vector-xiv0-section}

Fix a finite place $v<\infty$. We will discuss the construction of the vector $\xi_v^0\in V_{\Xi_v}$ in the unramified and ramified cases separately.

First, consider the case when $\pi_v$ is unramified. Then, $\Xi_v$ is also unramified. For the additive character $\psi_v$, assume that its conductor is $\delta_v^{-1}\mathcal{O}_{F_v}$ for some $\delta_v\in F_v$. Define $\psi_v'(x)=\psi_v(\delta_v^{-1}x)$. Indeed, $\psi_v'$ is an unramified additive character of $F_v$ (in the sense that the conductor is $\mathcal{O}_{F_v}$). Note that the projection $V_{\Xi_v}\twoheadrightarrow V_{\pi_v}$ induces an isomorphism $V_{\Xi_v}^{K_v}\rightarrow V_{\pi_v}^{K_v}$. Let $\xi_v^0\in V_{\Xi_v}^{K_v}$ be the unique element that projects onto the distinguished vector in $V_{\pi_v}^{K_v}$. Normalize the Whittaker functional $\ell_v$ so that its associated Whittaker function $W_{\xi_v^0}\in \mathcal{W}_v(\Xi_v,\psi_v)$ satisfies that
\[
    W_{\xi_v^0}\begin{pmatrix}
    \delta_v^{-1} & \\ & 1
\end{pmatrix}=1.
\]
This normalization is equivalent to
\[
    W'_{\xi_v^0}(1)=1,
\]
where $W'_{\xi_v^0}\in\cl{W}(\Xi_v,\psi_v')$ is given by
\[
    W'_{\xi_v^0}(g):=W_{\xi_v^0}\bigg(\begin{pmatrix}
    \delta_v^{-1} & \\ & 1
\end{pmatrix}g\bigg).
\]

For any unramified character $\chi_v$ of $F_v^{\times}$, following \cite[\S 1.5]{matringe2013essential}, the zeta integral gives us
\begin{align*}
    Z_{\psi_v}(s,W_{\xi_v^0},\chi_v)&:=\int_{F_v^{\times}}W_{\xi_v^0}\begin{pmatrix}
        x& \\ & 1
    \end{pmatrix}\chi_v(x)|x|_v^{s-\frac{1}{2}}\mathrm{d}x \\ 
    &= \chi_v(\delta_v)^{-1}|\delta_v|_v^{\frac{1}{2}-s}\int_{F_v^{\times}}W_{\xi_v^0}'\begin{pmatrix}
        x& \\ & 1
    \end{pmatrix}\chi_v(x)|x|_v^{s-\frac{1}{2}}\mathrm{d}x \\
    & = \chi_v(\delta_v)^{-1}|\delta_v|_v^{\frac{1}{2}-s}Z_{\psi_v'}(s,W_{\xi_v^0}',\chi_v) \\
    & = \chi_v(\delta_v)^{-1}|\delta_v|_v^{\frac{1}{2}-s}L(s,\pi_v\times \chi_v).
\end{align*}
Note that if $\psi_v$ is already unramified at $v$, then our choice and normalization will directly give $L(s,\pi_v\times \chi_v)$.

Now, we turn to the case when $\pi_v$ is ramified. We first need the following lemma.

\begin{lemma}
    Let $v$ be a finite place and $\pi_v$ be an irreducible representation of $\GL_2(F_v)$. Let $\Xi_v$ denote the standard module whose unique irreducible quotient is $\pi_v$ as in \zcref{rep-xiv-prop}. Then, we have the following:
    \begin{enumerate}[label=\rm{(\arabic*)}]
        \item $\pi_v$ is generic if and only if $\Xi_v$ is irreducible;
        \item $\Xi_v$ has a unique irreducible subrepresentation $\rho_v$, and $\rho_v$ is generic.
    \end{enumerate}
\end{lemma}
\begin{proof}
    The first statement is exactly \cite[Corollary 1.2]{heiermann2013tempered}. For the second statement, we first see that $\Xi_v$ admits a unique irreducible subrepresentation $\rho_v$ by \cite[Theorem 3.3 (ii)]{JacquetLanglands1970}. The genericity of $\rho_v$ follows from \zcref{rep-xiv-prop} (3).
\end{proof}


Let $\rho_v$ be the unique irreducible subrepresentation of $\Xi_v$. Fix a Whittaker functional $\ell_v$ on $\Xi_v$, and consider its nonzero restriction to $\rho_v$. For any $\xi\in V_{\rho_v}$, define
\[
    \varphi_{\xi}(a)=W_{\xi}\begin{pmatrix}a& \\& 1\end{pmatrix}
\]
for any $a\in F_v^{\times}$. The space of all functions of the form $\varphi_{\xi}$ is the Kirillov model $\mathcal{K}_v(\rho_v,\psi_v)$ corresponding to $\rho_v$. By \cite[\S 2.4]{schmidt2002some}, the map $\xi\mapsto \varphi_{\xi}$ is injective, and the image contains $C_c^{\infty}(F_v^{\times})$. Now, let $\xi_v^0\in V_{\rho_v}$ be the unique vector such that $\varphi_{\xi_v^0}=\mathbf{1}_{\mathcal{O}_{F_v}^{\times}}$. Since $\rho_v$ is a subrepresentation of~$\Xi_v$, $\xi_v^0$ can also be viewed as a vector in $V_{\Xi_v}$. 

\begin{lemma}
    The vector $\xi_v^0$ is fixed by $P_2(\mathcal{O}_{F_v})$.
\end{lemma}
\begin{proof}
    We only need to prove that $\xi_v^0$ is fixed by $m(x):=\sm{x&0\\0&1}$ and $n(y):=\sm{1&y\\0&1}$ for any $x\in \mathcal{O}_{F_v}^{\times}$ and $y\in \mathcal{O}_{F_v}$. For $m(x)$, note that 
\[
    \varphi_{m(x)\xi_v^0}=m(x)\varphi_{\xi_v^0}=\mathbf{1}_{\mathcal{O}_{F_v}^{\times}},
\]
and injectivity shows that $m(x)\xi_v^0=\xi_v^0$. For $n(y)$, note that
\[
    \varphi_{n(y)\xi_v^0}(a)=W_{\xi_v^0}\bigg(\m{a& \\ &1}n(y)\bigg)=\psi_v(ay)\varphi_{\xi_v^0}(a).
\]
The conductor of $\psi_v$ must contain $\mathcal{O}_{F_v}$ (since the conductor of $\psi$ is $\mathfrak{d}^{-1}$), and thus $\varphi_{n(y)\xi_v^0}=\mathbf{1}_{\mathcal{O}_{F_v}^{\times}}$. Injectivity again implies $n(y)\xi_v^0=\xi_v^0$.
\end{proof}

Since $\Xi_v$ is smooth, there exists some $m_v\in\Z^+$ such that $\xi_v^0$ is fixed by a principal congruence subgroup
\[
    K_v(m_v):=\left\{g\in \GL_2(\mathcal{O}_{F_v}):g\equiv I_2 \mod{\mathfrak{p}_v^{m_v}}\right\}.
\]
For any $g=\sm{a&b\\c&d}\in K_{1,v}(\mathfrak{p}_v^{m_v})$, we have
\[
    g=\begin{pmatrix}a&b \\c&d\end{pmatrix}=\begin{pmatrix}a-bcd^{-1}&bd^{-1} \\0&1\end{pmatrix}\begin{pmatrix}1&0 \\c&d
\end{pmatrix}\in P_2(\mathcal{O}_{F_v})K_v(m_v).
\]
Therefore, $\xi_v^0$ is fixed by $K_{1,v}(\mathfrak{p}_v^{m_v})$, and any $g=\sm{a&b\\c&d}\in K_{0,v}(\mathfrak{p}_v^{m_v})$ acts on $\xi_v^0$ by $\omega_{\pi_v}(d)$.

Finally, for any unramified character $\chi_v$ on $F_v^{\times}$, the zeta integral gives us
\begin{align*}
Z_{\psi_v}(s,W_{\xi_v^0},\chi_v):=\int_{F_v^{\times}}W_{\xi_v^0}\begin{pmatrix}
        x& \\ & 1
    \end{pmatrix}\chi_v(x)|x|_v^{s-\frac{1}{2}}\mathrm{d}x
    =\int_{F_v^{\times}}\mathbf{1}_{\mathcal{O}_{F_v}^{\times}}(x)\chi_v(x)|x|_v^{s-\frac{1}{2}}\mathrm{d}x
    =1.
\end{align*}

\subsection{Construction and properties of $U_{\xi}$ and $V_{\xi}$}

For each $v\mid \infty$, choose an arbitrary nonzero vector $\xi_v^0\in V_{\pi_v}$. Define
\[
    \xi=\bigotimes_{v} \xi_v^0.
\]
For any $g=(g_v)\in \GL_2(\mathbb{A}_F)$, define
\[
    W_{\xi}(g)=\prod_{v}W_{\xi_v^0}(g_v).
\]
This is well defined because $W_{\xi_v^0}(g_v)=1$ at almost all finite places. Note that $W_{\xi}(n(y)g)=\psi(y)W_{\xi}(g)$ for any $y\in \mathbb{A}_F$ and $W_{\xi}(zI_2g)=\omega_{\pi}(z)W_{\xi}(g)$ for any $z\in \mathbb{A}_F^{\times}$. Thus $W_{\xi}$ is $Z(F)$-invariant.

Define
\[
    U_{\xi}(g):=\sum_{a\in F^{\times}}W_{\xi}\bigg(\begin{pmatrix}
    a& \\ & 1
\end{pmatrix}g\bigg).
\]
Following \cite[\S 3.2]{booker-krishnamurthy-gln}, this sum converges absolutely and uniformly on compact subsets to a continuous function on $\GL_2(\mathbb{A}_F)$ which is cuspidal along the unipotent radical of the standard Borel subgroup of $\GL_2(\mathbb{A}_F)$. Since $\omega_{\pi}$ is assumed to be automorphic, as a function on $\GL_2(\mathbb{A}_F)$, $U_{\xi}$ is left invariant under both $P_2(F)$ and $Z(F)$.

Let $\alpha=\begin{pmatrix}
    0 & 1\\ 1&0
\end{pmatrix}$, and $\widetilde{W}_{\xi}(g)=W_{\xi}(\alpha\;{^tg^{-1}})$. Define
\[
    V_{\xi}(g):=\sum_{a\in F^{\times}}\wt{W}_\xi\bigg(\begin{pmatrix}
    a& \\ & 1
\end{pmatrix}\;{^tg^{-1}}\bigg).
\]
Then,
\begin{align*}
V_{\xi}(g) =\sum_{a\in F^{\times}}\widetilde{W}_{\xi}\bigg(\begin{pmatrix}
    a& \\ & 1
\end{pmatrix}\;{^tg^{-1}}\bigg) =\sum_{a\in F^{\times}}W_{\xi}\bigg(\alpha\begin{pmatrix}
    a^{-1}& \\ & 1
\end{pmatrix}g\bigg)= \sum_{a\in F^{\times}}W_{\xi}\bigg(\alpha\begin{pmatrix}
    a& \\ & 1
\end{pmatrix}g\bigg).
\end{align*}
Note that $V_{\xi}(g)=U_{\xi}(\alpha g)$. Indeed, we have
\begin{align*}
    U_{\xi}(\alpha g)=\sum_{a\in F^{\times}}W_{\xi}\bigg(\begin{pmatrix}
    a& \\ & 1
\end{pmatrix}\alpha g\bigg)=\sum_{a\in F^{\times}}W_{\xi}\bigg(\begin{pmatrix}
    1& \\ & a
\end{pmatrix}\alpha g\bigg)&=\sum_{a\in F^{\times}}W_{\xi}\bigg(\alpha\begin{pmatrix}
    a& \\ & 1
\end{pmatrix} g\bigg) \\
& = V_{\xi}(g).
\end{align*}
Consequently, $V_\xi$ is left invariant under both $Q_2(F)$ and $Z(F)$. 

For a finite place $v$, let $m_v=0$ if $\pi_v$ is unramified and let $m_v$ be the positive integer obtained in \zcref{vector-xiv0-section} if $\pi_v$ is ramified. Define $\mathfrak{n}=\prod_{v<\infty}(\mathfrak{p}_v\cap \mathcal{O}_F)^{m_v}\subset F$. From the previous discussion, we see that $\xi$ is fixed by $K_1(\mathfrak{n})$, so $U_\xi$ is right $K_1(\fr{n})$-invariant.

\begin{theorem}
\zlabel{uxi=vxi-thm}
    We have $U_{\xi}(g)=V_{\xi}(g)$ for all $g\in \GL_2(F_{\infty})m(\mathbb{A}_F^{\times})Z(\mathbb{A}_F)K_0(\mathfrak{n})$.
\end{theorem}
\begin{proof}
    Note that both $Z(\mathbb{A}_F)$ and $K_0(\mathfrak{n})$ act on $\xi$ through the central character $\omega_{\pi}$. For the second group, for any $k\in K_{0}(\mathfrak{n})$, the action is defined by
    \[
        \Xi_f(k)\cdot \xi=\prod_{\substack{v<\infty \\ m_v>0}}\omega_{\pi_v}((k_v)_{22})\;\xi.
    \]
    Therefore, it is sufficient to prove that $U_{\xi}$ and $V_{\xi}$ agree on $\GL_2(F_{\infty})m(\mathbb{A}_F^{\times})$.

    Let $u_{\xi}(a):=U_{\xi}(m(a))$ and $v_{\xi}(a):=V_{\xi}(m(a))$ be two functions in $C^{\infty}(F^{\times}\backslash \mathbb{A}_F^{\times})$. For any unitary Hecke character $\chi$, consider the following two integrals
    \begin{align*}
        I(s;u_{\xi},\chi)&:=\int_{F^{\times}\backslash\mathbb{A}_F^{\times}}u_{\xi}(a)\chi(a)|a|^{s-\frac{1}{2}}\mathrm{d}a, \\
        I(s;v_{\xi},\chi)&:=\int_{F^{\times}\backslash\mathbb{A}_F^{\times}}v_{\xi}(a)\chi(a)|a|^{s-\frac{1}{2}}\mathrm{d}a.
        \end{align*}
    By \cite[Lemma 6.4-6.5]{cogdell-ps-i}, the first integral is absolutely convergent when $\mathrm{Re}(s)\gg 0$ and the second integral is absolutely convergent when $\mathrm{Re}(s)\ll 0$. Moreover, by Propositions 6.1 and 6.2 in loc.~cit., the above two integrals both admit analytic continuation to all $s\in \mathbb{C}$. Unfolding gives us
    \begin{align*}
        I(s;u_{\xi},\chi) =\int_{F^{\times}\backslash\mathbb{A}_F^{\times}}u_{\xi}(a)\chi(a)|a|^{s-\frac{1}{2}}\mathrm{d}a
         & =\int_{\mathbb{A}_F^{\times}}W_{\xi}\begin{pmatrix}
            a&0 \\ 0 &1
        \end{pmatrix}\chi(a)|a|^{s-\frac{1}{2}}\mathrm{d}a \\
        & =\prod_{v}Z_{\psi_v}(s,W_{\xi_v^0},\chi_v)
    \end{align*}
    and 
    \begin{align*}
        I(s;v_{\xi},\chi) =\int_{F^{\times}\backslash\mathbb{A}_F^{\times}}v_{\xi}(a)\chi(a)|a|^{s-\frac{1}{2}}\mathrm{d}a 
        & =\int_{\mathbb{A}_F^{\times}}\widetilde{W}_{\xi}\begin{pmatrix}
            a&0 \\ 0 &1
        \end{pmatrix}\chi^{-1}(a)|a|^{\frac{1}{2}-s}\mathrm{d}a \\
        & =\prod_{v}Z_{\psi_v}(1-s,\widetilde{W}_{\xi_v^0},\chi_v^{-1}).
    \end{align*}
    Suppose now that $\chi$ is unramified at all finite places. By the standard Phragm\'en--Lindel\"of argument, our analytic hypotheses imply that the completed $L$-functions are bounded in vertical strips. Then by \cite[Proposition 6.3]{cogdell-ps-i}, together with our assumptions on functional equations, we have that $I(s;u_{\xi},\chi)=I(s;v_{\xi},\chi)$ and that both are bounded in vertical strips. If $\chi$ is not unramified at all finite places, choose $t\in \wh{\cl{O}}_F^{\times}$ such that $\chi(t)\neq 1$. Note that $m(t)=\sm{t&\\&1}\in K_1(\mathfrak{n})$. Therefore, we have
    \begin{align*}
    I(s;u_{\xi},\chi)=\int_{F^{\times}\backslash\mathbb{A}_F^{\times}}u_{\xi}(a)\chi(a)|a|^{s-\frac{1}{2}}\mathrm{d}a 
    = \int_{F^{\times}\backslash\mathbb{A}_F^{\times}}u_{\xi}(ta)\chi(ta)|ta|^{s-\frac{1}{2}}\mathrm{d}a 
    =\chi(t)I(s;u_{\xi},\chi),
    \end{align*}
    which forces $I(s;u_{\xi},\chi)=0$. The same argument holds for $I(s;v_{\xi},\chi)$. Consequently, $I(s;u_{\xi},\chi)=I(s;v_{\xi},\chi)$ for any unitary Hecke character $\chi$, and both are bounded in vertical strips. Then by \cite[Lemma 11.3.1]{JacquetLanglands1970}, we have $u_{\xi}=v_{\xi}$, implying that $U_{\xi}=V_{\xi}$ on $m(\mathbb{A}_F^{\times})$. The last paragraph of the proof of \cite[Proposition 3.1]{booker-krishnamurthy-gln} shows that the two functions agree on $\GL_2(F_{\infty})m(\mathbb{A}_F^{\times})$.
\end{proof}

\begin{corollary}
\zlabel{uxi-corollary}
We have
\[
    U_\xi(g)=U_\xi\bigg(\m{0&1\\1&0}g\bigg)
\]
for all $g\in \GL_2(F_{\infty})m(\mathbb{A}_F^{\times})Z(\mathbb{A}_F)K_0(\mathfrak{n})$.
\end{corollary}
\begin{proof}
    This simply follows from \zcref{uxi=vxi-thm} and the fact that $V_\xi(g)=U_\xi(\sm{0&1\\1&0}g)$.
\end{proof}

\section{An automorphic form}

In this section, we will construct an $h$-tuple of functions and prove that they assemble to an automorphic form. We follow the method in \cite[\S 7]{zhang-hmf}, adapted to the setting of automorphic forms.

Throughout this section, we fix some $\xi_v\in V_{\pi_v}$ for each $v\mid\infty$ and write $\xi_\infty=\otimes_{v\mid\infty}\xi_v$. We also write $\xi_f^0=\otimes_{v<\infty}\xi_v^0$. For $1\leq j\leq h$, define
\[
    \Phi_{\xi_\infty,j}(g)=U_{\xi_\infty\otimes\xi_f^0}((g,g_j))=V_{\xi_\infty\otimes\xi_f^0}((g,g_j))
\]
for $g\in\GL_2(F_\infty)$, where the second equality follows from \zcref{uxi=vxi-thm}. We will now dedicate the rest of this section to establishing the automorphy of the $h$-tuple $(\Phi_{\xi_\infty,1},\ldots,\Phi_{\xi_\infty,h})$.

For convenience, for a function $f:\GL_2(F_\infty)\rightarrow\C$, we write $(f|\gamma)(g)=f(\gamma g)$ for $\gamma\in\GL_2(F_\infty)$ and extend the action linearly to the group ring $\C[\GL_2(F_\infty)]$. We will write $\gamma$ for the element in $\GL_2(F_\infty)$ and $[\gamma]$ for the one in $\C[\GL_2(F_\infty)]$ to avoid possible confusion.

\subsection{Preliminary lemmas}

We first start with some preliminary properties of $\Phi_{\xi_\infty,j}$.

\begin{lemma}
\zlabel{phi-t-inv}
    For all $b\in\fr{t}_j^{-1}$, we have
    \[
        \Phi_{\xi_\infty,j}|T^b=\Phi_{\xi_\infty,j},
    \]
    where $T^b:=\sm{1&b\\0&1}$.
\end{lemma}
\begin{proof}
    Fix $b\in\fr{t}_j^{-1}$. It is easy to check that $g_j^{-1}T^{-b}g_j=T^{-t_jb}\in K_1(\fr{n})$. Now, since $U_{\xi_\infty\otimes\xi_f^0}$ is left $P_2(F)$-invariant and right $K_1(\fr{n})$-invariant, we have
    \begin{align*}
        (\Phi_{\xi_\infty,j}|T^b)(g)=U_{\xi_\infty\otimes\xi_f^0}((T^bg,g_j))=U_{\xi_\infty\otimes\xi_f^0}((g,T^{-b}g_j))&=U_{\xi_\infty\otimes\xi_f^0}((g,g_jT^{-t_jb}))\\
        &=U_{\xi_\infty\otimes\xi_f^0}((g,g_j))
        =\Phi_{\xi_\infty,j}(g).
    \end{align*}
\end{proof}

\begin{lemma}
\zlabel{phi-eps-inv}
    For all $\eps\in\cl{O}_F^\times$, we have
    \[
        \Phi_{\xi_\infty,j}|\sm{\eps&0\\0&1}=\Phi_{\xi_\infty,j}.
    \]
\end{lemma}
\begin{proof}
    Since $U_{\xi_\infty\otimes\xi_f^0}$ is left $P_2(F)$-invariant and right $K_1(\fr{n})$-invariant, we have
    \begin{align*}
        (\Phi_{\xi_\infty,j}|\sm{\eps&0\\0&1})(g)=U_{\xi_\infty\otimes\xi_f^0}((\sm{\eps&0\\0&1}g,g_j))=U_{\xi_\infty\otimes\xi_f^0}((g,\sm{\eps^{-1}&0\\0&1}g_j))&=U_{\xi_\infty\otimes\xi_f^0}((g,g_j\sm{\eps^{-1}&0\\0&1}))\\
        &=U_{\xi_\infty\otimes\xi_f^0}((g,g_j))
        =\Phi_{\xi_\infty,j}(g).
    \end{align*}
\end{proof}

\begin{proposition}
\zlabel{phi-a-inv}
    For all $c\in\fr{t}_j\fr{n}$, we have
    \[
        \Phi_{\xi_\infty,j}|A_c=\Phi_{\xi_\infty,j},
    \]
    where $A_c:=\sm{1&0\\c&1}$.
\end{proposition}
\begin{proof}
    Note that $\sm{0&1\\1&0}A_c=T^c\sm{0&1\\1&0}$ and $g_j^{-1}A_{-c}g_j=A_{-ct_j^{-1}}\in K_1(\fr{n})$ for all $c\in\fr{t}_j\fr{n}$. We thus have
    \begin{align*}
        \Phi_{\xi_\infty,j}(A_cg)=U_{\xi_\infty\otimes\xi_f^0}((A_cg,g_j))&=U_{\xi_\infty\otimes\xi_f^0}((\sm{0&1\\1&0}A_cg,\sm{0&1\\1&0}g_j)) \\
        &=U_{\xi_\infty\otimes\xi_f^0}((T^c\sm{0&1\\1&0}g,\sm{0&1\\1&0}g_j)) \\
        &=U_{\xi_\infty\otimes\xi_f^0}((\sm{0&1\\1&0}g,T^{-c}\sm{0&1\\1&0}g_j)) \\
        &=U_{\xi_\infty\otimes\xi_f^0}((\sm{0&1\\1&0}g,\sm{0&1\\1&0}A_{-c}g_j)) \\
        &=U_{\xi_\infty\otimes\xi_f^0}((g,A_{-c}g_j)) \\
        &=U_{\xi_\infty\otimes\xi_f^0}((g,g_jA_{-ct_j^{-1}})) \\
        &=U_{\xi_\infty\otimes\xi_f^0}((g,g_j))=\Phi_{\xi_\infty,j}(g).
    \end{align*}
\end{proof}

\subsection{The Hecke action}

Fix $j$ with $1\leq j\leq h$ and let $\wt{j}$ denote the integer with $[\fr{t}_j\fr{t}_{\wt{j}}\fr{n}]=1$ in the class group of $F$. Choose $q_j\in\cl{O}_F$ with $(q_j)=\fr{t}_j\fr{t}_{\wt{j}}\fr{n}$ and let $H_j=\sm{0&-1\\q_j&0}$. Fix an element $p\in\cl{O}_F$ such that $\fr{p}=(p)$ is a prime with $\fr{p}\nmid\fr{t}_j\fr{t}_{\wt{j}}\fr{n}$, $\pi_\fr{p}$ is unramified, and $p\equiv1\pmod{\fr{n}}$. For a set $\cl{F}$ of representatives of $\cl{O}_F/(p)$, define
\[
    \cl{T}_{p,\cl{F}}:=\bm{p&0\\0&1}+\sum_{\alpha\in\cl{F}}\bm{1&\alpha\\0&p}.
\]

\begin{proposition}
\zlabel{hecke-fricke-prop}
    There exists a constant $\lambda_\fr{p}\in\C$ such that
    \begin{align*}
        \Phi_{\xi_\infty,j}|\cl{T}_{p,\cl{F}}&=\lambda_\fr{p}\Phi_{\xi_\infty,j} \\
        \Phi_{\xi_\infty,j}|H_j^{-1}\cl{T}_{p,\cl{F}}H_j&=\lambda_\fr{p}\Phi_{\xi_\infty,j}.
    \end{align*}
    In particular,
    \[
        \Phi_{\xi_\infty,j}|(H_j^{-1}\cl{T}_{p,\cl{F}}H_j-\cl{T}_{p,\cl{F}})=0.
    \]
\end{proposition}
\begin{proof}
    Let $M=\{\sm{p&0\\0&1}\}\cup\{\sm{1&\alpha\\0&p}\mid\alpha\in\cl{F}\}$. For $\delta\in M \subseteq Z(F)P_2(F)$, we have
    \[
        \Phi_{\xi_\infty,j}(\delta g)=U_{\xi_\infty\otimes\xi_f^0}((\delta g,g_j))=U_{\xi_\infty\otimes\xi_f^0}((g,g_j r_\delta))=U_{\xi_\infty\otimes\Xi_f(r_\delta)\xi_f^0}((g,g_j)),
    \]
    where $r_\delta=g_j^{-1}\delta^{-1} g_j$.

    Here we have
    \[
        g_j^{-1}\sm{p&0\\0&1}^{-1} g_j=\sm{p^{-1}&0\\0&1},\qquad g_j^{-1}\sm{1&\alpha\\0&p}^{-1} g_j=\sm{1&-t_j\alpha/p\\0&p^{-1}}.
    \]
    For a finite place $v\neq\fr{p}$, we claim that $(r_\delta)_v\in K_{1,v}(\fr{p}_v^{m_v})$. Indeed, this simply follows from the facts that $p$ is a unit at $v$, $p\equiv1\pmod{\fr{n}}$, and $t_j\alpha\in\wh{\cl{O}}_F$. Hence,
    \[
        \Xi_v(r_\delta)\xi_v^0=\xi_v^0
    \]
    for a finite place $v\neq\fr{p}$.

    For $v=\fr{p}$, it is easy to check that
    \[
        K_\fr{p}\m{p&0\\0&1}^{-1}K_\fr{p}=\bigsqcup_{\delta\in M}\delta^{-1}K_\fr{p}.
    \]
    Hence,
    \[
        (\Phi_{\xi_\infty,j}|\cl{T}_{p,\cl{F}})(g)=\sum_{\delta\in M} U_{\xi_\infty\otimes\Xi_f(r_\delta)\xi_f^0}((g,g_j)).
    \]
    Since $\xi_\fr{p}^0\in V_{\Xi_\fr{p}}^{K_\fr{p}}$ and $(g_j)_\fr{p}\in K_\fr{p}$, by \zcref{hecke-action-on-xiv}, we have
    \[
        \sum_{\delta\in M}\Xi_\fr{p}(r_\delta)\xi_\fr{p}^0=\lambda_\fr{p}\xi_\fr{p}^0,
    \]
    where
    \[
        \lambda_\fr{p}=\lambda_{\Xi_\fr{p}}\Big(\mathbf{1}_{K_\fr{p}\sm{p&0\\0&1}^{-1}K_\fr{p}}\Big)\in\C.
    \]

    To summarize, we obtain that
    \[
        \sum_{\delta\in M}\Xi_f(r_\delta)\xi_f^0=\lambda_\fr{p}\xi_\fr{p}^0\otimes\bigotimes_{v\neq\fr{p}}\xi_v^0=\lambda_\fr{p}\xi_f^0.
    \]
    By linearity, it follows that
    \[
        (\Phi_{\xi_\infty,j}|\cl{T}_{p,\cl{F}})(g)=\sum_\delta U_{\xi_\infty\otimes\Xi_f(r_\delta)\xi_f^0}((g,g_j))= \lambda_\fr{p}U_{\xi_\infty\otimes\xi_f^0}((g,g_j))=(\lambda_\fr{p}\Phi_{\xi_\infty,j})(g).
    \]

    Now, let $M'=H_j^{-1}MH_j$. For $\delta'\in M' \subseteq Z(F)Q_2(F)$, we have
    \[
        \Phi_{\xi_\infty,j}(\delta' g)=V_{\xi_\infty\otimes\xi_f^0}((\delta' g,g_j))=V_{\xi_\infty\otimes\xi_f^0}((g,g_j r_{\delta'}))=V_{\xi_\infty\otimes\Xi_f(r_{\delta'})\xi_f^0}((g,g_j)),
    \]
    where $r_{\delta'}=g_j^{-1}\delta'^{-1} g_j$ as before.

    Here we have
    \[
        g_j^{-1}H_j^{-1}\sm{p&0\\0&1}^{-1} H_jg_j=\sm{1&0\\0&p^{-1}},\qquad g_j^{-1}H_j^{-1}\sm{1&\alpha\\0&p}^{-1} H_jg_j=\sm{p^{-1}&0\\ \frac{\alpha q_j}{pt_j} & 1}.
    \]
    As before, we have $(r_{\delta'})_v\in K_{1,v}(\fr{p}_v^{m_v})$ for a finite place $v\neq\fr{p}$. This follows from the facts that $p$ is a unit at $v$, $p\equiv 1\pmod{\fr{n}}$, $\alpha\in\cl{O}_F$, and $q_j/t_j\in\fr{t}_{\wt{j}}\fr{n}$.

    For $v=\fr{p}$, since $\xi_\fr{p}^0\in V_{\Xi_\fr{p}}^{K_\fr{p}}$ and $(H_jg_j)_\fr{p}\in K_\fr{p}$, by \zcref{hecke-action-on-xiv}, we have
    \[
        \sum_{\delta'\in M'}\Xi_\fr{p}(r_{\delta'})\xi_\fr{p}^0=\lambda_\fr{p}\xi_\fr{p}^0.
    \]

    In this way, we also obtain that 
    \[
        \sum_{\delta'\in M'}\Xi_f(r_{\delta'})\xi_f^0=\lambda_\fr{p}\xi_\fr{p}^0\otimes\bigotimes_{v\neq\fr{p}}\xi_v^0=\lambda_\fr{p}\xi_f^0.
    \]
    By linearity, it follows that
    \[
        (\Phi_{\xi_\infty,j}|H_j^{-1}\cl{T}_{p,\cl{F}}H_j)(g)=\sum_{\delta'\in M'} V_{\xi_\infty\otimes\Xi_f(r_{\delta'})\xi_f^0}((g,g_j))= \lambda_\fr{p}V_{\xi_\infty\otimes\xi_f^0}((g,g_j))=(\lambda_\fr{p}\Phi_{\xi_\infty,j})(g).
    \]
\end{proof}

\begin{corollary}
\zlabel{hecke-fricke-commute}
    Let $\cl{F}^\times$ be a set of representatives of $(\cl{O}_F/(p))^\times$. Then, 
    \[
    \sum_{\alpha\in \cl{F}^\times}\Phi_{\xi_\infty,j}|([\gamma_{p,-\alpha}]-1)[T^{\alpha/p}]=0,
    \]
    where $\gamma_{p,-\alpha}=\sm{p&-\alpha\\-\beta q_j&\frac{\alpha\beta q_j+1}{p}}\in\SG_1(\fr{t}_j,\fr{n})$ and $\beta$ is the unique element in $\cl{F}^\times$ such that $p\mid\alpha\beta q_j+1$.
\end{corollary}
\begin{proof}
    Let $\cl{F}=\cl{F}^\times\cup\{0\}$, which is a set of representatives of $\cl{O}_F/(p)$. It follows from \zcref{hecke-fricke-prop} that
    \[
        \Phi_{\xi_\infty,j}|(H_j^{-1}\cl{T}_{p,\cl{F}}H_j-\cl{T}_{p,\cl{F}})=0.
    \]
    The result then follows immediately from this.
\end{proof}

\subsection{Establishing the automorphy}
\zlabel{establish-automorphy}

We are now ready to prove the automorphy. Throughout this section, we will assume that $F$ is a number field that is not $\Q$ or imaginary quadratic. In fact, this section is the only part of the proof where this assumption is used.

Fix $j$ with $1\leq j\leq h$ and write $\Phi_j=\Phi_{\xi_\infty,j}$ for convenience. Let $H$ be the group generated by $T^b$ and $A_c$ for $b\in\cl{O}_F$ and $c\in\fr{t}_j\fr{n}$. Then, $\Phi_j$ is invariant under $H$ by \zcref{phi-t-inv,phi-a-inv}. Since $F$ is a number field that is not $\Q$ or imaginary quadratic, by \zcref{sgamma1-finite-index}, $H$ is a finite index subgroup of $\SG_1(\fr{t}_j,\fr{n})$. Let $u=[\SG_1(\fr{t}_j,\fr{n}):H]$ and choose $\gamma_1,\ldots,\gamma_u\in\SG_1(\fr{t}_j,\fr{n})$ such that
\[
    \SG_1(\fr{t}_j,\fr{n})=\bigsqcup_{i=1}^u H\gamma_i.
\]
We may replace $\gamma_i$ by $A_c\gamma_i$ or $T^b\gamma_i$ so that $\gamma_i=\sm{a_i&b_i\\c_i&d_i}$ has $a_i,c_i\neq 0$. Let
\[
    H_i=\gamma_i^{-1}H\gamma_i\cap H,\qquad\Psi_i=\Phi_j|\gamma_i-\Phi_j.
\]
Then, $\Psi_i$ is invariant under $H_i$.

\begin{lemma}
\label{psii-fourier-expansion}
There exists some $m\in\Z^+$ such that $T^{b m}\in H_i$ for all $b\in\cl{O}_F$ and all $1\leq i\leq u$.
\end{lemma}
\begin{proof}
	Let $\{\delta_1,\ldots,\delta_r\}$ be a basis of $\cl{O}_F$ over $\Z$. For each $1\leq i\leq u$ and $1\leq l\leq r$, since $[\SG_1(\fr{t}_j,\fr{n}):\gamma_i^{-1}H\gamma_i]=[\SG_1(\fr{t}_j,\fr{n}):H]<\infty$, there exists some $m_{il}\in\Z^+$ such that $\gamma_i^{-1}H\gamma_i(T^{\delta_l})^{m_{il}}=\gamma_i^{-1}H\gamma_i$. Set $m=\lcm_{1\leq i\leq u,1\leq l\leq r}\{m_{il}\}$. Then, \mbox{$\gamma_i^{-1}H\gamma_iT^{b m}=\gamma_i^{-1}H\gamma_i$} for all $b\in\cl{O}_F$ and all $1\leq i\leq u$. The result then follows.
\end{proof}

Fix $g\in\GL_2(F_\infty)$. The function $x\mapsto \Psi_i(T^xg)$ is smooth and periodic under $m\cl{O}_F$ in $x$ by \zcref{psii-fourier-expansion}. By the Fourier theory, $\Psi_i(T^xg)$ has a Fourier expansion of the form
\[
    \Psi_i(T^xg)=\sum_{\eta\in\fr{d}^{-1}}\mu_{i,g}(\eta)\exp\bigg(2\pi i\cdot \tr_{F/\Q}\bigg(\frac{\eta x}{m}\bigg)\bigg).
\]
Here for $x=(x_v)_{v\mid\infty}\in F_\infty$ (or $x\in F\hookrightarrow F_\infty$), we define
\[
    \tr_{F/\Q}(x):=\sum_{v\text{ real}}x_v+2\sum_{v\text{ complex}}\Re(x_v).
\]

Now, let $p\in\cl{O}_F$ such that $\fr{p}=(p)$ is a prime  with $\fr{p}\nmid\fr{t}_j\fr{t}_{\wt{j}}\fr{n}$, $\pi_\fr{p}$ is unramified, and $p\equiv 1\pmod{\fr{n}}$. Let $\cl{F}^\times$ be a set of representatives of $(\cl{O}_F/(p))^\times$. By \zcref{hecke-fricke-commute}, we have
\[
    0=\sum_{\alpha\in \cl{F}^\times}\Phi_j|([\gamma_{p,-\alpha}]-1)[T^{\alpha/p}]=\sum_{i=1}^u\sum_{\substack{\alpha\in\cl{F}^\times \\ \gamma_{p,-\alpha}\in H\gamma_i}}\Psi_i|[T^{\alpha/p}].
\]
Evaluating this at $T^xg$ gives
\[
    \sum_{i=1}^u\sum_{\substack{\alpha\in\cl{F}^\times \\ \gamma_{p,-\alpha}\in H\gamma_i}}\sum_{\eta\in\fr{d}^{-1}}\mu_{i,g}(\eta)\exp\bigg(2\pi i\cdot \tr_{F/\Q}\bigg(\frac{\eta (x+\alpha/p)}{m}\bigg)\bigg)=0.
\]
By looking at the Fourier coefficient of $\eta$, this implies that for each $\eta\in\fr{d}^{-1}$,
\begin{align}
\label{mu-exp-sum}
    \sum_{i=1}^u\sum_{\substack{\alpha\in\cl{F}^\times \\ \gamma_{p,-\alpha}\in H\gamma_i}}\mu_{i,g}(\eta)\exp\bigg(2\pi i\cdot\tr_{F/\Q}\bigg(\frac{\eta\alpha}{pm}\bigg)\bigg)=0.
\end{align}

\begin{lemma}
\label{psii-u-inv}
    For all $1\leq i\leq u$, $\eta\in\fr{d}^{-1}\smallsetminus\{0\}$, and $g\in\GL_2(F_\infty)$, we have $\mu_{i,g}(\eta)=0$. In particular, $\Psi_i$ is left $U(F_\infty)$-invariant.
\end{lemma}
\begin{proof}
    Fix $\eta\in\fr{d}^{-1}\smallsetminus\{0\}$ and $g\in\GL_2(F_\infty)$. For each $1\leq k\leq u$, write $\gamma_k=\sm{a_k&b_k\\c_k&d_k}$ as before. Note that $a_k\neq 0$, $c_k\neq 0$, and $((a_k),(c_k))=1$ by our choice of $\gamma_k$. By \cite[Lemma~A.8]{zhang-hmf}, we may choose $r_k\in\cl{O}_F$ for each $1\leq k\leq u$ such that
\begin{enumerate}[label=(P\arabic*)]
	\item $p_k=a_k+r_kc_k$ and $(p_k)$ is a prime of degree $1$;
	\item $(p_k)\nmid m\N(\fr{d})\fr{t}_j\fr{t}_{\wt{j}}\fr{n}$ and $(p_k)\nmid\eta\fr{d}$ for all $1\leq k\leq u$;
	\item all $\N((p_1)),\ldots,\N((p_u))$ are distinct rational primes.
\end{enumerate}
    Since $a_k\equiv1\pmod{\fr{n}}$ and $c_k\in\fr{n}$, we have $p_k\equiv 1\pmod{n}$ for each $1\leq k\leq u$.

    Let $\alpha_k=-b_k-r_kd_k$. Since $((p_k),(\alpha_k))=1$ and $(p_k)$ is a prime of degree~$1$, by \cite[Lemma~A.4]{zhang-hmf},
\[
	\cl{F}_k:=\{a\alpha_k\mid a\in\Z,1\leq a\leq\N(p_k)-1\}
\]
is a set of representatives of $(\cl{O}_F/(p_k))^\times$. For $\alpha\in\cl{F}_k$, we write
\begin{align}
	\gamma_{p_k,-\alpha}=\m{p_k&-\alpha\\-\beta q_j&\frac{\alpha\beta q_j+1}{p_k}}
\end{align}
as before, where $\beta\in\cl{F}_k$ is the unique element such that $p_k\mid \alpha\beta q_j+1$. Define
\begin{align*}
	\cl{F}_{i,k}:=\{\alpha\in\cl{F}_k\mid \gamma_{p_k,-\alpha}\in H\gamma_i\}.
\end{align*}
We claim that $\cl{F}_{k,k}\neq\emptyset$ for $1\leq k\leq u$. Indeed, $T^{r_k}\gamma_k=\sm{p_k&-\alpha_k\\**&*}$ so there exists some $x_k\in\fr{t}_j\fr{n}$ such that $\gamma_{p_k,-\alpha_k}=\sm{1&0\\x_k&1}T^{r_k}\gamma_k$.
In particular, $\alpha_k\in \cl{F}_{k,k}$ as $\gamma_{p_k,-\alpha_k}=A_{t_k}T^{r_k}\gamma_k\in H\gamma_k$. Applying (\ref{mu-exp-sum}) with $\cl{F}^\times=\cl{F}_k$, we obtain that
\begin{align}
\label{mu-exp-sum-ik}
    \sum_{i=1}^u\mu_{i,g}(\eta)\sum_{\alpha\in\cl{F}_{i,k}}\bigg(\exp\bigg(2\pi i\cdot\tr_{F/\Q}\bigg(\frac{\eta\alpha}{p_km}\bigg)\bigg)\bigg)=0.
\end{align}

Let $P_k=\N((p_k))$. Define
\[
    s_{i,k}=\{a\in\Z\mid 1\leq a\leq P_k-1,\,a\alpha_k\in\cl{F}_{i,k}\}\subseteq\{1,\ldots,P_k-1\}.
\]
Write $n_k=\tr_{F/\Q}(\eta\alpha_k\cdot\frac{P_k}{p_k})\in\Z$. Note that $P_k\nmid m$ by (P2). Also, since $(p_k)\nmid \alpha_k\eta\fr{d}$ and $(p_k)\nmid(\N(\fr{d}))$, we have $P_k\nmid n_k$ by \cite[Lemma~A.6]{zhang-hmf}. Then, for $a\in\{1,\ldots,P_k-1\}$, 
\begin{align*}
	\tr_{F/\Q}\bigg(\frac{\eta a\alpha_k}{p_km}\bigg)=\frac{a}{m P_k}\cdot\tr_{F/\Q}\bigg(\eta\alpha_k \cdot\frac{P_k}{p_k}\bigg)=\frac{n_ka}{mP_k},
\end{align*}
and hence
\begin{align*}
	S_{i,k}:=\sum_{\alpha\in \cl{F}_{i,k}}\exp\bigg(2\pi i\cdot\tr_{F/\Q}\bigg(\frac{\eta\alpha}{p_km}\bigg)\bigg)&=\sum_{a\in s_{i,k}}\exp\bigg(2\pi i\cdot\tr_{F/\Q}\bigg(\frac{\eta a\alpha_k}{p_km}\bigg)\bigg) \\
    &=\sum_{a\in s_{i,k}}\exp\bigg(2\pi i\cdot\frac{n_ka}{mP_k}\bigg).
\end{align*}

In conclusion, we obtain the data $(P_k,m_k=m,n_k,s_{i,k})_{i,k=1}^u$ which satisfies that
\begin{enumerate}[label=\rm{(\arabic*)}]
	\item all $P_k$ are distinct rational primes by (P1) and (P3);
	\item $P_k\nmid m_kn_k$ for all $k$ by (P1), (P2), and \cite[Lemma~A.6]{zhang-hmf};
	\item $P_k\nmid m_i$ for all $i$ and $k$ by (P2);
	\item $s_{i,k}\subseteq\{1,\ldots,P_k-1\}$ by the definition of $s_{i,k}$;
	\item $s_{i,k}\cap s_{i^\prime,k}=\emptyset$ for $i\neq i^\prime$ by the definition of $s_{i,k}$;
	\item $s_{i,i}\neq\emptyset$ for all $i$ as $\cl{F}_{i,i}\neq\emptyset$ for all $i$.
\end{enumerate}
In particular, the data $(P_k,m_k=m,n_k,s_{i,k})_{i,k=1}^u$ satisfies the requirements in \cite[Lemma~7.4]{zhang-hmf}, so we have $\det((S_{i,k})_{i,k=1}^u)\neq 0$. By (\ref{mu-exp-sum-ik}),
\begin{align*}
	\sum_{i=1}^u\mu_i(\eta)\thin S_{i,k}= 0.
\end{align*}
for all $1\leq k\leq u$. This then implies that $\mu_i(\eta)=0$ for all $1\leq i\leq u$.
\end{proof}

\begin{corollary}
\zlabel{phi-sgamma1-inv}
    We have $\Psi_i=0$ for all $1\leq i\leq u$. In particular, $\Phi_j$ is invariant under $\SG_1(\fr{t}_j,\fr{n})$.
\end{corollary}
\begin{proof}
    We first show that $\Psi_i$ is invariant under $\SL_2(F_\infty)$. By \zcref{psii-u-inv}, $\Psi_i$ is left invariant under $U(F_\infty)$. Choose some $c_0\in F^\times$ such that $A_{c_0}=\sm{1&0\\c_0&1}\in H_i$, which exists since $H_i$ has finite index in $\SG_1(\fr{t}_j,\fr{n})$. Now, $T^{-1/c_0}A_{c_0}T^{-1/c_0}=\sm{0&-1/c_0\\c_0&0}$ and $\sm{0&-1/c_0\\c_0&0}T^b\sm{0&-1/c_0\\c_0&0}^{-1}=A_{-c_0^2b}$ for all $b\in F_\infty$. As $b\mapsto -c_0^2b$ is bijective on $F_\infty$, this implies that $\Psi_i$ is left invariant under $A_c$ for all $c\in F_\infty$. Since the matrices $T^b$ and $A_c$ for all $b,c\in F_\infty$ generate $\SL_2(F_\infty)$ (see e.g.~\cite[Chapter~XIII, Lemma~8.1]{lang-algebra}), we obtain that $\Psi_i$ is invariant under $\SL_2(F_\infty)$.

    Now, let $r\in\Z^+$ such that $\gamma_i^r\in H_i$. As $\Psi_i$ is invariant under $\SL_2(F_\infty)$, we have
    \[
        0=\Phi_j|\gamma_i^r-\Phi_j=\Phi_j|([\gamma_i]-1)([\gamma_i^{r-1}]+\cdots+[\gamma_i]+1)=\Psi_i|([\gamma_i^{r-1}]+\cdots+[\gamma_i]+1)=r\Psi_i.
    \]
    Hence, $\Psi_i=0$.
\end{proof}

\begin{corollary}
    For $1\leq j\leq h$, $\Phi_{\xi_\infty,j}=\Phi_j$ is invariant under $\Gamma_1(\fr{t}_j,\fr{n})$. 
\end{corollary}
\begin{proof}
    By \zcref{phi-t-inv,phi-eps-inv,phi-sgamma1-inv}, $\Phi_j$ is invariant under $T^b$ for all $b\in\fr{t}_j^{-1}$, $\sm{\eps&0\\0&1}$ for all $\eps\in\cl{O}_F^\times$, and $\SG_1(\fr{t}_j,\fr{n})$. It then follows from \zcref{gamma1-generator} that these matrices generate $\Gamma_1(\fr{t}_j,\fr{n})$.
\end{proof}

We will now assemble $\Phi_{\xi_\infty,1},\ldots,\Phi_{\xi_\infty,h}$ to an automorphic form $\Phi_{\xi_\infty}$. For $g=(g_\infty,g_f)\in\GL_2(\A_F)$, by (\ref{adelic-decompose}), there exist some $\gamma\in\GL_2(F)\hookrightarrow\GL_2(\A_F)$ and a unique $j$ with $1\leq j\leq h$ such that $\gamma g\in g_j\GL_2(F_\infty)K_1(\fr{n})$. We then define
\[
    \Phi_{\xi_\infty}(g)=\Phi_{\xi_\infty,j}(\gamma g_\infty)=U_{\xi_\infty\otimes\xi_f^0}(\gamma g_\infty, g_j).
\]
It is easy to check that $\Phi_{\xi_\infty}$ is well-defined.

\begin{proposition}
    We have $\Phi_{\xi_\infty}\in\cl{A}(\GL_2(F)\backslash\GL_2(\A_F))^{K_1(\fr{n})}$.
\end{proposition}
\begin{proof}
    The $K_1(\fr{n})$-invariance of $\Phi_{\xi_\infty}$ follows from the $\Gamma_1(\fr{t}_j,\fr{n})$-invariance of $\Phi_{\xi_\infty,j}$ for $1\leq j\leq h$. The smoothness, $K_\infty$-finiteness, and $Z(U(\fr{g}_\infty))$-finiteness of $\Phi_{\xi_\infty}$ follow from those of $\Phi_{\xi_\infty,j}$, which themselves follow from their definitions and the properties of $\pi_\infty$. The moderate growth of $\Phi_{\xi_\infty,j}$ is supplied by \cite{cogdell-ps-2009}, which then implies that of $\Phi_{\xi_\infty}$.
\end{proof}

\section{The automorphic representation}

\subsection{A Hecke eigenform}

We will now show that the automorphic form $\Phi_{\xi_\infty}$ is in fact a Hecke eigenform away from ramified primes of $\pi$. Throughout this section, we fix some $\xi_\infty=\otimes_{v\mid\infty}\xi_v$ with $\xi_v\in V_{\pi_v}$ for each $v\mid\infty$.

\begin{lemma}
\zlabel{phi-uxi-agree}
    We have
    \[
        \Phi_{\xi_\infty}(g)=U_{\xi_\infty\otimes\xi_f^0}(g)
    \]
    for all $g\in\GL_2(F_\infty)P_2(\A_{F,f})$.
\end{lemma}
\begin{proof}
    Write $g=(g_\infty,p_f)$ for $g_\infty\in\GL_2(F_\infty)$ and $p_f\in P_2(\A_{F,f})$. Write $p_f=\sm{a&b\\0&1}$, choose $j$ such that $(a)\fr{t}_j$ is principal, and choose $\alpha\in F^\times$ such that $(a)\fr{t}_j=(\alpha)$. In particular, $at_j/\alpha\in\wh{\cl{O}_F}^\times$. Since $F$ is dense in $\A_{F,f}$, we may choose $c\in F$ such that $b-c\in\alpha t_j^{-1}\wh{\cl{O}_F}$. Then,
    \[
        p_f=\m{a&b\\0&1}=\underbrace{\m{\alpha&c\\0&1}}_{\in P_2(F)}g_j\underbrace{\m{at_j/\alpha&(b-c)t_j/\alpha\\0&1}}_{\in K_1(\fr{n})}.
    \]
    Since both $\Phi_{\xi_\infty}$ and $U_{\xi_\infty\otimes\xi_f^0}$ are left $P_2(F)$-invariant and right $K_1(\fr{n})$-invariant, and they agree on $(g_\infty,g_j)$, it then follows that they agree on $g=(g_\infty,p_f)$.
\end{proof}

From now on, fix a finite place $v$ of $F$ such that $\pi_v$ is unramified. Let
\begin{align*}
    T_v=\mathbf{1}_{K_v\sm{\varpi_v&0\\0&1}K_v},\qquad S_v=\mathbf{1}_{K_v\sm{\varpi_v&0\\0&\varpi_v}K_v}.
\end{align*}
It is known that $\cl{H}(\GL_2(F_v),K_v)$ is generated by $T_v$, $S_v$, and $S_v^{-1}$. For a function $f$, a matrix $h$, and a function $H$ on $\GL_2(F_v)$, we define
\[
    R(h)f(g):=f(gh),\qquad R(H)f(g):=\int_{\GL_2(F_v)}H(h)f(gh)\dif h
\]
whenever they make sense.

\begin{lemma}
\zlabel{hecke-action-on-uxi}
    We have
    \[
        R(H)U_{\xi_\infty\otimes\xi_f^0}=\lambda_{\pi_v}(H)U_{\xi_\infty\otimes\xi_f^0}
    \]
    for all $H\in\cl{H}(\GL_2(F_v),K_v)$.
\end{lemma}
\begin{proof}
    Write $\xi'=\xi_\infty\otimes\prod_{v'\nmid v\infty}\xi_{v'}^0$ so that $\xi_\infty\otimes\xi_f^0=\xi'\otimes\xi_v^0$. For any $h\in\GL_2(F_v)$, we have
    \[
        R(h)U_{\xi_\infty\otimes\xi_f^0}(g)=U_{\xi_\infty\otimes\xi_f^0}(gh)=U_{\xi'\otimes\Xi_v(h)\xi_v^0}(g).
    \]
    Integrating on both sides or using the double coset description of $\cl{H}(\GL_2(F_v),K_v)$ yields that
    \[
        R(H)U_{\xi_\infty\otimes\xi_f^0}=U_{\xi'\otimes\Xi_v(H)\xi_v^0}=\lambda_{\Xi_v}(H)U_{\xi'\otimes\xi_v^0}=\lambda_{\pi_v}(H)U_{\xi_\infty\otimes\xi_f^0}.
    \]
\end{proof}
\begin{remark}
    When $H=S_v$, we have
    \[
        \lambda_{\pi_v}(S_v)=\omega_{\pi_v}(\varpi_v)\in\C^\times.
    \]
    Indeed, $\pi_v$ and $\Xi_v$ have the same central character $\omega_{\pi_v}$, so $\lambda_{\pi_v}(S_v)\xi_v^0=\Xi_v(S_v)\xi_v^0=\omega_{\pi_v}(\varpi_v)\xi_v^0$.
\end{remark}

\begin{proposition}
\zlabel{phi-hecke-eigenform}
    We have
    \[
        R(H)\Phi_{\xi_\infty}=\lambda_{\pi_v}(H)\Phi_{\xi_\infty}
    \]
    for all $H\in\cl{H}(\GL_2(F_v),K_v)$.
\end{proposition}
\begin{proof}
    We will prove this in three steps. Let
    \[
        D_{\xi_\infty}=R(S_v)\Phi_{\xi_\infty}-\lambda_{\pi_v}(S_v)\Phi_{\xi_\infty}.
    \]
    We first show that
    \[
        R(T_v)\Phi_{\xi_\infty}-\lambda_{\pi_v}(T_v)\Phi_{\xi_\infty}=R(\sm{\varpi_v&0\\0&1}^{-1})D_{\xi_\infty}.
    \]
    Then, we show that $D_{\xi_\infty}$ is right $\SL_2(F_\infty)$-invariant. Finally, we show that $D_{\xi_\infty}=0$. From these three steps and the fact that $T_v$, $S_v$, and $S_v^{-1}$ generate $\cl{H}(\GL_2(F_v),K_v)$, the result then follows immediately.

    Note that
    \[
        K_v\m{\varpi_v&0\\0&1}K_v=\m{1&0\\0&\varpi_v}K_v\sqcup\bigsqcup_{\alpha\in\cl{O}_{F,v}/\fr{p}_v}\m{\varpi_v&\alpha\\0&1}K_v.
    \]
    By the right $K_v$-invariance of $\Phi_{\xi_\infty}$ and $U_{\xi_\infty\otimes\xi_f^0}$, the fact that $\sm{\varpi_v&\alpha\\0&1}\in \GL_2(F_\infty)P_2(\A_{F,f})$, and \zcref{phi-uxi-agree,hecke-action-on-uxi}, we have that on $g\in\GL_2(F_\infty)P_2(\A_{F,f})$,
    \begin{align*}
        R(T_v)\Phi_{\xi_\infty}&=R\big(\sm{1&0\\0&\varpi_v}\big)\Phi_{\xi_\infty}+\sum_{\alpha\in\cl{O}_{F,v}/\fr{p}_v}R\big(\sm{\varpi_v&\alpha\\0&1}\big)\Phi_{\xi_\infty} \\
        &=R\big(\sm{1&0\\0&\varpi_v}\big)\Phi_{\xi_\infty}+\sum_{\alpha\in\cl{O}_{F,v}/\fr{p}_v}R\big(\sm{\varpi_v&\alpha\\0&1}\big)U_{\xi_\infty\otimes\xi_f^0} \\
        &=R\big(\sm{1&0\\0&\varpi_v}\big)\Phi_{\xi_\infty}+R(T_v)U_{\xi_\infty\otimes\xi_f^0}-R\big(\sm{1&0\\0&\varpi_v}\big)U_{\xi_\infty\otimes\xi_f^0} \\
        &=R\big(\sm{1&0\\0&\varpi_v}\big)\Phi_{\xi_\infty}-R\big(\sm{1&0\\0&\varpi_v}\big)U_{\xi_\infty\otimes\xi_f^0}+\lambda_{\pi_v}(T_v)\Phi_{\xi_\infty},
    \end{align*}
    This implies that
    \[
        R(T_v)\Phi_{\xi_\infty}-\lambda_{\pi_v}(T_v)\Phi_{\xi_\infty}=R\big(\sm{1&0\\0&\varpi_v}\big)\Phi_{\xi_\infty}-R\big(\sm{1&0\\0&\varpi_v}\big)U_{\xi_\infty\otimes\xi_f^0}
    \]
    on $\GL_2(F_\infty)P_2(\A_{F,f})$. Now, by the same set of arguments, on $\GL_2(F_\infty)P_2(\A_{F,f})$, we have
    \begin{align*}
        R\big(\sm{1&0\\0&\varpi_v}\big)\big(\Phi_{\xi_\infty}-U_{\xi_\infty\otimes\xi_f^0}\big)&=R\big(\sm{\varpi_v^{-1}&0\\0&1}\big)R\big(\sm{\varpi_v&0\\0&\varpi_v}\big)\big(\Phi_{\xi_\infty}-U_{\xi_\infty\otimes\xi_f^0}\big) \\
        &=R\big(\sm{\varpi_v^{-1}&0\\0&1}\big)R(S_v)\big(\Phi_{\xi_\infty}-U_{\xi_\infty\otimes\xi_f^0}\big) \\
        &=R\big(\sm{\varpi_v^{-1}&0\\0&1}\big)\big(R(S_v)\Phi_{\xi_\infty}-\lambda_{\pi_v}(S_v)U_{\xi_\infty\otimes\xi_f^0}\big) \\
        &=R\big(\sm{\varpi_v^{-1}&0\\0&1}\big)\big(R(S_v)\Phi_{\xi_\infty}-\lambda_{\pi_v}(S_v)\Phi_{\xi_\infty}\big).
    \end{align*}
    Thus, we have
    \[
        R(T_v)\Phi_{\xi_\infty}-\lambda_{\pi_v}(T_v)\Phi_{\xi_\infty}=R(\sm{\varpi_v&0\\0&1}^{-1})D_{\xi_\infty}
    \]
    on $\GL_2(F_\infty)P_2(\A_{F,f})$. For any $g_f\in\GL_2(\A_{F,f})$, we can approximate $g_fm(\det(g_f)^{-1})$ by elements in $\SL_2(F)$ by strong approximation for $\SL_2$. Since $\Phi_{\xi_\infty}$ and hence $D_{\xi_\infty}$ are left $\GL_2(F)$-invariant and the equality holds with no restriction on the archimedean coordinates, the equality then holds on all $\GL_2(\A_F)$.

    Now, we show that $D_{\xi_\infty}$ is right $\SL_2(F_\infty)$-invariant. First, by the right $K_v$-invariance of $\Phi_{\xi_\infty}$ and the first step, we have that both $D_{\xi_\infty}$ and $R(\sm{\varpi_v&0\\0&1}^{-1})D_{\xi_\infty}$ are right $K_v$-invariant. In particular, $D_{\xi_\infty}$ is right $K_v$- and $\sm{\varpi_v&0\\0&1}K_v\sm{\varpi_v&0\\0&1}^{-1}$-invariant. We claim that $\SL_2(F_v)$ is contained in the group generated by these two groups. Indeed, the groups generate
    \[
        \bigg(\m{\varpi_v&0\\0&1}\m{0&1\\1&0}\m{\varpi_v&0\\0&1}^{-1}\bigg)\m{0&1\\1&0}=\m{\varpi_v&0\\0&\varpi_v^{-1}}.
    \]
    Together with matrices of the form $T^x=\sm{1&x\\0&1}$ and $A_x=\sm{1&0\\x&1}$ for $x\in\cl{O}_{F,v}$, these matrices generate the group $\SL_2(F_v)$. Hence, $D_{\xi_\infty}$ is right $\SL_2(F_v)$-invariant. Since $\SL_2(F_v)$ is normal in $\GL_2(\A_F)$, this implies that $D_{\xi_\infty}$ is also left $\SL_2(F_v)$-invariant. Now, $D_{\xi_\infty}$ is left $\SL_2(F)$-invariant as $\Phi_{\xi_\infty}$ is. By strong approximation for $\SL_2$, we thus obtain that $D_{\xi_\infty}$ is left $\SL_2(\A_F)$-invariant, and hence left $\SL_2(F_\infty)$-invariant. Since $\SL_2(F_\infty)$ is normal in $\GL_2(\A_F)$, this then implies that $D_{\xi_\infty}$ is right $\SL_2(F_\infty)$-invariant.

    Finally, we show that $D_{\xi_\infty}=0$. Consider the map $\iota$ given by $\eta\mapsto D_\eta$. As $R(S_v)-\lambda_{\pi_v}(S_v)$ only acts on the finite place $v$, it follows that $\iota$ is a map of $(\fr{g}_\infty, K_\infty)$-modules since the map $\eta\mapsto\Phi_\eta$ is. In particular, $\Ker\,\iota$ is a $(\fr{g}_\infty, K_\infty)$-submodule of $V_{\pi_\infty}$, and
    \[
        D_{\dif\pi_\infty(X)\eta}=\dif R(X)D_\eta
    \]
    for all $X\in\fr{g}_\infty$ and $\eta\in V_{\pi_\infty}$. Since $D_\eta$ is right $\SL_2(F_\infty)$-invariant, we have
    \[
        D_{\dif\pi_\infty(X)\eta}(g)=\frac{\dif}{\dif t}\bigg|_{t=0}D_\eta(g\exp(tX))=\frac{\dif}{\dif t}\bigg|_{t=0}D_\eta(g)=0
    \]
    for all $X\in\fr{sl}_2(F_\infty)$. Thus, $\dif\pi_\infty(X)\eta\in\Ker\,\iota$ for all $\eta\in V_{\pi_\infty}$ and $X\in\fr{sl}_2(F_\infty)$. Since $\pi_\infty$ can be assumed to be generic by \zcref{archimedean-rep}, we can choose a nonzero $\psi_\infty$-Whittaker functional $\ell_\infty$, a vector $\eta\in V_{\pi_\infty}$ with $\ell_\infty(\eta)\neq0$, some $X\in\mathrm{Lie}(N(F_\infty))$ with $\dif\psi_\infty(X)\neq 0$, such that
    \[
        \ell_\infty(\dif\pi_\infty(X)\eta)=\dif\psi_\infty(X)\ell_\infty(\eta)\neq 0.
    \]
    In particular, $\dif\pi_\infty(X)\eta\neq 0$, so $\Ker\,\iota\neq 0$. Since $\pi_\infty$ is irreducible, this implies that $\Ker\,\iota=V_{\pi_\infty}$. Thus, $D_\eta=0$ for all $\eta\in V_{\pi_\infty}$.
\end{proof}

\subsection{The isobaric representation}

Using the Hecke eigenform $\Phi_{\xi_\infty}$, we are now ready to construct the isobaric representation required for \zcref{main-thm}, following the idea in \cite[Theorem~A]{cogdell-ps-i}. We first show that $\Phi_{\xi_\infty}$ is nonzero.

\begin{lemma}
\zlabel{phi-nonzero}
    The function $\Phi_{\xi_\infty}$ is nonzero for some $\xi_\infty=\otimes_{v\mid\infty}\xi_v$ with $\xi_v\in V_{\pi_v}$.
\end{lemma}
\begin{proof}
    Write $n(x)=\sm{1&x\\0&1}$ and $m(y)=\sm{y&0\\0&1}$. For $y\in\A_F^\times$, by \zcref{phi-uxi-agree}, we have
    \begin{align*}
        \Phi_{\xi_\infty}(n(x)m(y))=U_{\xi_\infty\otimes\xi_f^0}(n(x)m(y))&=\sum_{\alpha\in F^\times} W_{\xi_\infty\otimes\xi_f^0}(m(\alpha)n(x)m(y)) \\
        &=\sum_{\alpha\in F^\times}\psi(\alpha x) W_{\xi_\infty\otimes\xi_f^0}(m(\alpha y)),
    \end{align*}
    where we use the fact that $m(\alpha)n(x)m(y)=n(\alpha x)m(\alpha y)$. The orthogonality of characters gives that
    \[
        \int_{F\backslash\A_F}\Phi_{\xi_\infty}(n(x)m(y))\ov{\psi(x)}dx=W_{\xi_\infty\otimes\xi_f^0}(m(y)).
    \]
    Choose $y=(y_v)\in\A_F^\times$ by setting
    \[
        y_v=
        \begin{cases}
            1&\text{ if }v\mid\infty,\\
            1&\text{ if }v<\infty\text{ and }\pi_v\text{ is ramified},\\
            \delta_v^{-1}&\text{ if }v<\infty\text{ and }\pi_v\text{ is unramified}.
        \end{cases}
    \]
    Indeed, $\delta_v^{-1}=1$ for all but finitely many places $v$, so $y\in\A_F^\times$. Now, $W_{\xi_v^0}(m(y_v))=1$ for all $v<\infty$ by our choices in \zcref{vector-xiv0-section}, so
    \[
        W_{\xi_\infty\otimes\xi_f^0}(m(y))=\prod_{v\mid\infty}W_{\xi_v}(I_2)=\prod_{v\mid\infty}\ell_v(\xi_v).
    \]
    As $\ell_v$ is a nonzero $\psi_v$-Whittaker functional, we may choose $\xi_v\in V_{\pi_v}$ with $\ell_v(\xi_v)\neq 0$ so that
    \[
        \int_{F\backslash\A_F}\Phi_{\xi_\infty}(n(x)m(y))\ov{\psi(x)}dx=W_{\xi_\infty\otimes\xi_f^0}(m(y))=\prod_{v\mid\infty}\ell_v(\xi_v)\neq 0.
    \]
    It then follows that $\Phi_{\xi_\infty}\neq 0$ for this particular choice $\xi_\infty=\otimes_{v\mid\infty}\xi_v$.
\end{proof}

Fix some $\xi_\infty=\otimes_{v\mid\infty}\xi_v$ with $\xi_v\in V_{\pi_v}$ such that $\Phi_{\xi_\infty}\neq 0$. Let $\cl{H}$ be the global Hecke algebra and let
\[
    V=\cl{H}\cdot\Phi_{\xi_\infty}=\Span_\C\{R(H)\Phi_{\xi_\infty}\mid H\in\cl{H}\}.
\]
Indeed, $V\neq 0$ by \zcref{phi-nonzero}. Let $V'\subseteq V$ be a maximal proper $\cl{H}$-submodule. Since $V\neq 0$ is generated by $\Phi_{\xi_\infty}$, we must have $\Phi_{\xi_\infty}\notin V'$. Now, let $\Sigma$ be the representation corresponding to the quotient $V/V'$. Then, we have the following result.

\begin{proposition}
\zlabel{sigmav-unram}
    The representation $\Sigma$ is an irreducible automorphic representation of $\GL_2(\A_F)$. Moreover, if $v$ is a finite place where $\pi_v$ is unramified, then $\Sigma_v$ is unramified and $\Sigma_v\cong\pi_v$.    
\end{proposition}
\begin{proof}
    By \cite[Proposition~4.5~and~\S 4.6]{borel-jacquet}, $\Sigma$ is an irreducible automorphic representation of $\GL_2(\A_F)$.

    For the second part, fix a finite place $v$ where $\pi_v$ is unramified. Let $\Sigma^{(v)}=\bigotimes_{w\neq v}'\Sigma_w$. For $f\in V$, let $\ov{f}$ denote its image under $V\twoheadrightarrow V_\Sigma$. Note that $\ov{\Phi_{\xi_\infty}}\neq 0$ since $\Phi_{\xi_\infty}\notin V'$. Write
    \[
        \ov{\Phi_{\xi_\infty}}=\sum_{i=1}^l x_i\otimes y_i
    \]
    for $x_i\in V_{\Sigma_v}$ and $y_i\in V_{\Sigma^{(v)}}$. Here we may assume that each $x_i\neq 0$ and all $y_i$ are linearly independent. Now, for $k_v\in K_v\subseteq K_1(\fr{n})$,
    \[
        \sum_{i=1}^l \Sigma_v(k_v)x_i\otimes y_i=\Sigma_v(k_v)\ov{\Phi_{\xi_\infty}}=\ov{\Phi_{\xi_\infty}}=\sum_{i=1}^l x_i\otimes y_i.
    \]
    By the linear independence of $y_i$, it follows that $\Sigma_v(k_v)x_i=x_i$ for all $k_v\in K_v$ and $1\leq i\leq l$. In particular, $0\neq x_1\in V_{\Sigma_v}^{K_v}$, so $\Sigma_v$ is unramified.
    
    For the Hecke eigencharacter, we have
    \[
        \sum_{i=1}^l \Sigma_v(H)x_i\otimes y_i=\Sigma_v(H)\ov{\Phi_{\xi_\infty}}=\ov{R(H)\Phi_{\xi_\infty}}=\lambda_{\pi_v}(H)\ov{\Phi_{\xi_\infty}}=\sum_{i=1}^l \lambda_{\pi_v}(H) x_i\otimes y_i
    \]
    for all $H\in\cl{H}(\GL_2(F_v),K_v)$, where we use \zcref{phi-hecke-eigenform}. Similarly, it follows that $\Sigma_v(H)x_i=\lambda_{\pi_v}(H)x_i$ for all $H\in\cl{H}(\GL_2(F_v),K_v)$ and $1\leq i\leq l$. As $x_i\neq 0$, this implies that $\lambda_{\Sigma_v}=\lambda_{\pi_v}$. From this, it follows that $\Sigma_v\cong\pi_v$.
\end{proof}

By \zcref{autom-isobaric}, we may now replace $\Sigma$ by an isobaric representation $\Pi$ such that $\Sigma_v\cong\Pi_v$ at every finite place $v$ where $\Sigma_v$ is unramified. In particular, by \zcref{sigmav-unram},
\[
    \Pi_v\cong\Sigma_v\cong\pi_v
\]
at every finite place $v$ where $\pi_v$ is unramified. Now, the uniqueness of the isobaric representation $\Pi$ simply follows from the strong multiplicity one for isobaric representations \cite[Theorem~4.4]{jacquet-shalika-mult-one}.

\bibliographystyle{amsalpha}
\bibliography{ref}

\end{document}